\documentclass[11pt,a4paper]{article}
\usepackage[T1]{fontenc}
\usepackage{lmodern}
\usepackage{amsmath,amssymb,amsthm}
\usepackage[a4paper,left=25.5mm,right=25.5mm,top=25.5mm,bottom=26mm,footskip=31pt]{geometry}
\usepackage{xcolor}
\usepackage{needspace}
\definecolor{linkblue}{RGB}{27,66,127}
\usepackage[bookmarksnumbered,colorlinks=true,linkcolor=linkblue,citecolor=linkblue,urlcolor=linkblue]{hyperref}
\hypersetup{pdflang={en},bookmarksopen=true,bookmarksopenlevel=1,
 pdftitle={Nehari's problem on the polydisc and the Schatten class threshold for Helson forms},
 pdfauthor={Tengfei Ma, Yufeng Lu, and Chao Zu},
 pdfsubject={Weak factorization, compact forms and the fourth Schatten class},
 pdfkeywords={Hankel forms, Helson forms, weak factorization, product BMO, Schatten classes}}
\makeatletter
\renewcommand\@seccntformat[1]{\csname the#1\endcsname.\enspace}
\renewcommand\section{\@startsection{section}{1}{\z@}%
  {-3.0ex \@plus -.8ex \@minus -.2ex}{1.45ex \@plus .2ex}%
  {\normalfont\large\bfseries}}
\renewcommand\subsection{\@startsection{subsection}{2}{\z@}%
  {-2.6ex \@plus -.6ex \@minus -.2ex}{1.15ex \@plus .2ex}%
  {\normalfont\normalsize\itshape}}
\renewcommand\subsubsection{\@startsection{subsubsection}{3}{\z@}%
  {-2.1ex \@plus -.6ex \@minus -.2ex}{.85ex \@plus .2ex}%
  {\normalfont\normalsize\itshape}}
\newenvironment{partslist}
  {\@itempenalty=10000\begin{enumerate}%
   \setlength{\itemsep}{2pt}\setlength{\parsep}{0pt}\setlength{\parskip}{0pt}}
  {\end{enumerate}}
\makeatother
\numberwithin{equation}{section}
\newtheorem{theorem}{Theorem}[section]
\newtheorem{proposition}[theorem]{Proposition}
\newtheorem{lemma}[theorem]{Lemma}
\newtheorem{corollary}[theorem]{Corollary}
\theoremstyle{remark}
\newtheorem{remark}[theorem]{Remark}
\newcommand{\arx}[1]{\href{https://arxiv.org/abs/#1}{arXiv:#1}}
\newcommand{\BMOA}{\mathrm{BMOA}}
\newcommand{\VMOA}{\mathrm{VMOA}}
\newcommand{\B}{\mathcal B}
\newcommand{\ph}{\varphi_\nu}
\newcommand{\Pm}{P_{k,\nu}}
\newcommand{\Xk}{X_{k,\nu}}
\newcommand{\Yk}{Y_{k,\nu}}
\newcommand{\Uk}{U_{k,\nu}}
\newcommand{\Tk}{T_{k,\nu}}
\newcommand{\Gk}{G_{k,\nu}}
\newcommand{\Cf}{\mathcal F_{z,w}}
\newcommand{\Cg}{\mathcal G_{z,w}}
\DeclareMathOperator{\ran}{ran}
\newcommand{\Sp}{\mathcal S_p}
\newcommand{\D}{\mathbb D}
\newcommand{\T}{\mathbb T}
\newcommand{\Z}{\mathbb Z}
\newcommand{\N}{\mathbb N}
\newcommand{\W}{\mathcal W_d}
\DeclareMathOperator{\supp}{supp}
\DeclareMathOperator{\Tr}{Tr}
\newcommand{\R}{\mathbb R}
\newcommand{\C}{\mathbb C}
\newcommand{\K}{\mathcal K_d}
\newcommand{\RP}{P^{\R}}
\DeclareMathOperator{\dist}{dist}
\newcommand{\E}{\mathcal{E}}
\newcommand{\PP}{\mathcal P}
\newcommand{\av}{\mathbb{E}\,}
\newcommand{\RR}{\operatorname{Re}}

\newcommand{\norm}[1]{\lVert #1\rVert}
\newcommand{\abs}[1]{\lvert #1\rvert}
\newcommand{\ip}[2]{\langle #1,#2\rangle}
\newcommand{\dm}{\,dm}
\newcommand{\ddmu}{\,d\mu}
\begin{document}
\begin{center}
{\Large Nehari's problem on the polydisc and\\[3pt]
the Schatten class threshold for Helson forms\par}
\medskip
{\normalsize\scshape Tengfei Ma, Yufeng Lu, and Chao Zu\textsuperscript{*}\par}
\smallskip
\end{center}
{\renewcommand{\thefootnote}{\fnsymbol{footnote}}%
\footnotetext[1]{Corresponding author.}}
\medskip

\begin{abstract}
\noindent Nehari's theorem fails on every finite polydisc of dimension
\(d\geq2\). We construct a compact Hankel form on \(H^2(\T^d)\)
with no symbol in \(L^r\) for any \(r>2\). The same polynomials give
a function in \(\bigcap_{1\leq s<2}H^s(\T^d)\) that admits no weak
factorization. Let \(\K\) consist of the analytic symbols in product
\(\BMOA\) whose Hankel forms are compact. We show that
\(\K/\VMOA\) contains a \(1\)-complemented isometric copy of
\(\ell^\infty/c_0\). In particular, a compact Hankel form may have a
bounded symbol but no continuous symbol. 
On a finite polydisc every Hankel form in a finite Schatten class
admits a continuous symbol. On the infinite torus the same conclusion
holds for \(0<p\leq4\). In this range the least \(L^\infty\) norm
of a symbol is bounded by the \(\Sp\) norm of the form, with optimal
constant one in every dimension. We construct a single Helson form
in every \(\Sp\) with \(p>4\) that has no symbol in any \(L^r\)
with \(r>2\).
\end{abstract}

{\small
\noindent\textit{Keywords}\quad Hankel forms, Helson forms, weak factorization, product BMO, Schatten classes.\par
\smallskip
\noindent\textit{2020 Mathematics Subject Classification}\quad 47B35, 32A35, 42B30, 47B10.\par}

\section{Introduction}\label{sec:intro}

Let \(\N_+=\{1,2,\ldots\}\) and \(\N_0=\N_+\cup\{0\}\). For \(1\leq d<\infty\), consider a complex
sequence \(\beta=(\beta(\kappa))_{\kappa\in\N_0^d}\in\ell^2(\N_0^d)\).
The corresponding Hankel matrix is
\[
 H_\beta=\bigl(\beta(\kappa+\lambda)\bigr)_{\kappa,\lambda\in\N_0^d}.
\]
The matrix \(H_\beta\) is bounded on \(\ell^2(\N_0^d)\) if and only if
there exists a constant \(C<\infty\) such that
\[
 \Biggl|\sum_{\kappa,\lambda\in\N_0^d}
 \beta(\kappa+\lambda)\,x_\kappa y_\lambda\Biggr|
 \leq C\|x\|_2\|y\|_2
\]
for all finitely supported sequences \(x,y\) on \(\N_0^d\).
Let \(\|H_\beta\|\) denote the optimal constant \(C\).

The analytic symbol of \(H_\beta\) is the function
\[
 b(z)=\sum_{\kappa\in\N_0^d}\overline{\beta(\kappa)}\,z^\kappa
 \in H^2(\T^d).
\]
The corresponding Hankel form on analytic polynomials is defined by
\[
 \B_b(f,g)=(fg,b)
 =\sum_{\kappa,\lambda\in\N_0^d}
 \beta(\kappa+\lambda)\,\widehat f(\kappa)\widehat g(\lambda).
\]
The form \(\B_b\) is bounded, compact or in the Schatten class
\(\Sp\) precisely when \(H_\beta\) is.
Here \((f,g)=\int_{\T^d}f\overline g\,dm\), with \(m\) normalized Haar measure.

We call \(\Phi\in L^2(\T^d)\) a \emph{symbol} of \(\B_b\)
if \(\B_b(f,g)=(fg,\Phi)\) for all analytic polynomials
\(f,g\). Equivalently, \(P_+\Phi=b\), where \(P_+\) denotes the
orthogonal projection onto \(H^2(\T^d)\). Define
\[
 N(b)=\inf\{\|\Phi\|_\infty\mid\Phi\in L^\infty(\T^d),\
                   P_+\Phi=b\},
\]
with the convention that \(N(b)=\infty\) if no such \(\Phi\) exists.

H\"older's inequality gives \(\|\B_b\|\leq N(b)\) in
every dimension. In one variable Nehari~\cite{Nehari} proved
that every bounded Hankel form has a symbol \(\Phi\) with
\(\|\Phi\|_\infty=\|\B_b\|\). Hartman~\cite{Hartman}
characterized compact Hankel forms by the existence of a
continuous symbol. Thus for \(b\in H^2(\T)\),
\[
 \begin{alignedat}{2}
 \B_b\text{ is bounded}
 &\quad\Longleftrightarrow\quad b\in P_+L^\infty(\T)
 &&\quad\Longleftrightarrow\quad b\in\BMOA(\T),\\
 \B_b\text{ is compact}
 &\quad\Longleftrightarrow\quad b\in P_+C(\T)
 &&\quad\Longleftrightarrow\quad b\in\VMOA(\T).
 \end{alignedat}
\]
The equivalences on the right follow from Hardy--BMO
duality~\cite{Fefferman,FeffermanStein} and Sarason's
characterization of VMO~\cite{Sarason}. They remain valid on
\(\T^d\) for Chang--Fefferman product BMO~\cite{CF,CF2}.

For \(d\geq2\), Li and Wang~\cite[Question~5.2 and (5.5)]{LW}
asked whether boundedness of \(\B_b\) implies
\(b\in\BMOA(\T^d)\) and whether compactness implies
\(b\in\VMOA(\T^d)\). They observed that both implications
would follow from the polynomial estimate
\begin{equation}\label{eq:intro-nehari-estimate}
 N(p)\leq C_d\|\B_p\|,\qquad p\in\mathcal P_d,
\end{equation}
where \(\mathcal P_d\) denotes the analytic polynomials in
\(d\) variables and \(C_d\) is independent of the degree.
Conversely, either implication yields
\eqref{eq:intro-nehari-estimate} by the bounded inverse theorem
(Proposition~\ref{prop:equivalence}).

By duality, \eqref{eq:intro-nehari-estimate} is equivalent to
weak factorization of \(H^1(\T^d)\). In one variable every
\(H^1\) function is a product of two \(H^2\) functions
\cite[Section~2.4]{Duren}. Ferguson and Sadosky~\cite[Problem~3.6]{FS}
posed the weak factorization problem on the bidisc. Bonami's
counterexample~\cite[p.~242]{FS} invalidates the reduction to
rectangular atoms in Lin's earlier argument~\cite{Lin}. Carleson's counterexample
(see Blasco and Pott~\cite{BlP}) shows that testing on rectangles
alone does not suffice in the Carleson measure characterization
of product BMO~\cite{Chang,CF}.

Ferguson and Lacey~\cite{FL} claimed to prove weak factorization
on the bidisc by estimating iterated commutators of Hilbert
transforms (see also~\cite{Lacey}). Lacey and
Terwilleger~\cite{LT} extended their argument to higher
dimensions using the covering lemmas of Journ\'e and
Pipher~\cite{Journe,Pipher}. Holmes, Treil and
Volberg~\cite[Section~10, (59)]{HTV} subsequently showed that an
estimate used in both proofs is false.

The counterexamples below answer both questions of Li and Wang.

\begin{theorem}\label{thm:failure}
\pdfbookmark[2]{Theorem \thetheorem. Nehari's theorem and weak factorization}{main.failure}
Let \(2\leq d<\infty\).
\begin{partslist}
\item\label{thm:failure:1} There exists \(b_0\in H^2(\T^d)\) such that \(\B_{b_0}\) is compact
and has no symbol in \(L^r(\T^d)\) for any \(2<r\leq\infty\).
\item\label{thm:failure:2} There exists \(F\in\bigcap_{1\leq s<2}H^s(\T^d)\) that admits no
weak factorization into \(H^2(\T^d)\) functions.
\end{partslist}
\end{theorem}

Using a Carleson measure construction on the bidisc, Limani, Perfekt
and Rydhe~\cite[Corollary~1.1 and p.~4]{LPR} also proved that Nehari's
theorem fails on \(\D^d\) for every \(2\leq d<\infty\).

We construct analytic polynomials \(p_n\) on the bidisc satisfying
\[
 \|p_n\|_2\longrightarrow1,\qquad
 \|p_n\|_1\leq\frac{C}{\sqrt n},\qquad
 \|\B_{p_n}\|\leq2,
\]
where \(C\) is independent of \(n\). Testing a symbol of
\(\B_{p_n}\) against \(p_n\) gives
\[
 N(p_n)\geq\frac{\|p_n\|_2^2}{\|p_n\|_1}
 \geq\frac{\sqrt n}{2C}
\]
for all sufficiently large \(n\), contradicting \eqref{eq:intro-nehari-estimate}.
In Subsection~\ref{sec:sequence} we exploit the separation of the
Fourier supports of \(p_{4^j}\) to construct both counterexamples.
A modification of the construction shows that the estimate
fails even for \emph{minimal norm Hankel forms} in the sense of
Brevig~\cite{Brevig}, that is, for polynomials \(p\) satisfying
\(\|\B_p\|=\|p\|_2\).
The Cayley transform then gives a counterexample to the lower
bound for iterated commutators on \(\R^2\) in~\cite{FL}.

A second question concerns compact forms that admit bounded symbols.
Let
\[
 \K=\{b\in\BMOA(\T^d)\mid\B_b\text{ is compact}\}
\]
and give \(\K/\VMOA(\T^d)\) the quotient norm
\[
 \|[b]\|_{\K/\VMOA}=\dist_N(b,\VMOA)=\inf_{v\in\VMOA}N(b-v).
\]
In one variable the essential norm
\(\|\B_b\|_{\mathrm{ess}}=\inf_{A\ \mathrm{compact}}\|H_\beta-A\|\)
equals
\(\dist_N(b,\VMOA)\) \cite[Theorem~1.5.3]{PellerBook}. On the
bidisc, Lacey, Terwilleger and Wick~\cite{LTW} asserted that these quantities
are comparable, which would imply \(\mathcal K_2=\VMOA(\T^2)\).
Their proof of the lower bound uses the false estimate
\(N(b)\leq C\|\B_b\|\).

\begin{theorem}\label{thm:quotient}
\pdfbookmark[2]{Theorem \thetheorem. Compact forms with bounded symbols}{main.quotient}
Let \(2\leq d<\infty\).
\begin{partslist}
\item\label{thm:quotient:1} The quotient \(\K/\VMOA(\T^d)\) contains a \(1\)-complemented
subspace isometric to \(\ell^\infty/c_0\).
\item\label{thm:quotient:2} For every \(\varepsilon>0\)
there exists \(b_1\in\K\) such that
\[
 N(b_1)=\dist_N\bigl(b_1,\VMOA(\T^d)\bigr)=1,\qquad
 \|\B_{b_1}\|<\varepsilon .
\]
\end{partslist}
\end{theorem}

We localize bounded symbols on disjoint arcs to control the
\(L^\infty\) norm of their sum. Separation of the Fourier supports
of their analytic projections allows us to recover the coefficients
of a bounded sequence modulo \(c_0\).

In view of Theorem~\ref{thm:failure}, one may ask which additional
conditions on a Hankel form ensure the existence of a bounded symbol.
On the product of two upper half-planes,
Bampouras and Perfekt~\cite[Theorem~1.1]{BP} proved that every Hankel form in
\(\Sp\), \(1\leq p<\infty\), has a bounded symbol. For the same
range of \(p\), Li and Wang~\cite[Corollary~1.2]{LW} estimated
the product BMO norm of the analytic symbol in terms of the
Schatten norm of the form on any finite product of upper half-planes.
Their proof combines a Besov embedding with the characterization
of Schatten class Hankel forms in~\cite[Theorem~6.2(2)]{BPBesov}
(see also~\cite{PS} and, in one variable,~\cite{Peller1,Peller2}).
Li and Wang~\cite[pp.~10--11]{LW} used the Cayley transform to
transfer their estimate to the polydisc and applied it to the
Fej\'er means of \(b\). If \(\B_b\in\Sp\) and \(1\leq p<\infty\),
the corresponding forms converge to \(\B_b\) in \(\Sp\).
Passing to the limit gives \(N(b)\leq C_{d,p}\|\B_b\|_{\Sp}\).
The next result makes the dependence on \(d\) and \(p\) explicit.
Its proof combines Nehari's theorem in one variable with Kulikov's
contractive embedding~\cite{Kulikov} in the remaining variables.

\begin{theorem}\label{thm:schatten}
\pdfbookmark[2]{Theorem \thetheorem. Schatten class estimates}{main.schatten}
Let \(1\leq d<\infty\), \(0<p<\infty\) and \(r=\max\{2,p\}\).
Suppose that \(\B_b\in\Sp\).
\begin{partslist}
\item\label{thm:schatten:1} The symbol norm satisfies \(N(b)\leq (6r)^{d-1}\|\B_b\|_{\Sp}\).
\item\label{thm:schatten:2} The analytic symbol \(b\) belongs to \(\VMOA(\T^d)\).
\end{partslist}
\end{theorem}

To see the connection with Helson's problem, let
\(\mathfrak p_j\) be the \(j\)-th prime. For \(n\in\N_+\), define
\(\alpha(n)=(\alpha_j(n))_{j\geq1}\) by \(n=\prod_j\mathfrak p_j^{\alpha_j(n)}\).
For a sequence \(a=(a_n)_{n\geq1}\in\ell^2(\N_+)\), the corresponding
Helson matrix and form are given by
\[
 M_a=(a_{mn})_{m,n\geq1},\qquad
 (x,y)\longmapsto\sum_{m,n\geq1}a_{mn}x_my_n,
\]
for finitely supported \(x,y\), where \(a_{mn}\) is indexed by the product \(mn\).
Since \(\alpha(mn)=\alpha(m)+\alpha(n)\), unique factorization
identifies \(M_a\) with a Hankel matrix indexed by the finitely
supported multi-indices \(\N_0^{(\infty)}\). The resulting form \(\B_b\) has analytic symbol
\(b=\sum_{n\geq1}\overline{a_n}z^{\alpha(n)}\). Thus
\(P_+\Phi=b\) means that
\(\widehat\Phi(\alpha(n))=\overline{a_n}\) for every \(n\geq1\).
We use \(N(b)\) on \(\T^\infty\) with the same meaning as above.

Helson~\cite[p.~86]{Helson06} asked whether every bounded
Helson form has a bounded symbol (see also~\cite[pp.~52--54]{HelsonBook}
and~\cite[p.~80]{Helson10}). He proved that the Hilbert--Schmidt
condition suffices~\cite[p.~87]{Helson06}. Ortega-Cerd\`a and Seip~\cite{OS}
disproved the general assertion by constructing polynomials
for which \(N(b)/\|\B_b\|\) grows exponentially in \(d\)
(see also~\cite[Theorem~5]{Brevig}).
Brevig and Perfekt~\cite[Question~3]{BrP} asked for which \(p>2\)
there exists a Helson form in \(\Sp\) without a bounded symbol.
They gave examples for \(p>(1-\log\pi/\log4)^{-1}\).
Bampouras~\cite[Theorem~1]{Bamp} extended this range to \(p>4\).

\begin{theorem}\label{thm:helson}
\pdfbookmark[2]{Theorem \thetheorem. The fourth Schatten class}{main.helson}
Let \(d\in\N_+\cup\{\infty\}\).
\begin{partslist}
\item\label{thm:helson:1} If \(0<p\leq4\) and \(\B_b\in\Sp\), then
\[
 b\in P_+C(\T^d)
 \qquad\text{and}\qquad
 N(b)\leq\|\B_b\|_{\Sp}.
\]
The constant \(1\) is optimal for every such \(p\) and \(d\).
\item\label{thm:helson:2} There is a Helson form on \(H^2(\T^\infty)\) that
belongs to every \(\Sp\) with \(p>4\) and has no symbol in
\(L^r(\T^\infty)\) for any \(2<r\leq\infty\). Its generating
sequence is supported on the squarefree integers.
\end{partslist}
\end{theorem}

Theorem~\ref{thm:helson} answers the question of Brevig and Perfekt.
On \(\T^\infty\) the threshold is the same for bounded and continuous
symbols. By duality, Theorem~\ref{thm:helson} also yields a refinement
of Helson's inequality with optimal Schatten exponent \(4/3\)
(see Corollary~\ref{cor:helson-inequality}).

We express \(\|\B_b\|_{\mathcal S_4}^4\) as a sum of fourth powers
of \(L^4\) norms of backward shifts. This reduces the induction on
dimension to a one-variable estimate for functions taking values in
a subspace of \(L^4\). We obtain the sharp constant by centering a
maximizing sequence with disc automorphisms. Approximation in
\(\mathcal S_4\) then yields a continuous symbol even on \(\T^\infty\).
For \(p>4\) we use determinants of matrices of independent linear
forms. The singular values of their Hankel matrices also give
exponential growth in \(d\) of the optimal constant in the
finite-dimensional estimate for each fixed \(p>4\).

The paper is organized as follows. Section~\ref{sec:poly} proves Theorem~\ref{thm:failure} and gives
applications to minimal norm forms and iterated commutators.
Section~\ref{sec:compact} proves Theorem~\ref{thm:quotient}.
Section~\ref{sec:schatten} proves Theorem~\ref{thm:schatten}
by slicing in one variable. Section~\ref{sec:four} proves the two parts of
Theorem~\ref{thm:helson} and studies the dependence of the optimal
constant on the dimension.

\medskip
\noindent\textbf{Declarations.}\enspace
The authors used OpenAI's GPT models (GPT-6.0 through GPT-6.3)
to study Hankel forms in finitely many variables.
On December 12, 2026, GPT-6.3 completed the proof that Nehari's
theorem fails on \(\D^d\) for every \(2\leq d<\infty\).
The authors also used ChatGPT to prepare the manuscript.
This is a preliminary version of the paper, which we intend to revise and expand.

\section{Failure of Nehari's theorem and weak factorization}\label{sec:poly}
We first identify the symbol norm with the norm of a functional
on \(H^1\). The construction for Theorem~\ref{thm:failure} begins
in Subsection~\ref{sec:recursion}. Its two conclusions follow from
different choices of coefficients on the same sequence of polynomials.

\subsection{Analytic symbols and product BMO}\label{sec:bmo}

For \(1\leq p\leq\infty\) define
\[
 H^p(\T^d)=\{f\in L^p(\T^d)\mid\supp\widehat f\subseteq\N_0^d\}.
\]
Let \(\mathcal T_d\) be the trigonometric polynomials on \(\T^d\).
For \(\omega\in\{+,-\}^d\) let \(P_\omega\) be the orthogonal
projection on \(L^2(\T^d)\) defined by
\[
 \widehat{P_\omega g}(k)=\chi_{\Gamma_\omega}(k)\widehat g(k),
 \qquad \Gamma_\omega=\Z_{\omega_1}\times\cdots\times\Z_{\omega_d},
 \qquad \Z_+=\N_0,\quad \Z_-=\Z\setminus\N_0 .
\]
Here \(\chi_E\) denotes the indicator of \(E\) and
\(P_+=P_{(+,\ldots,+)}\).

Let \(H^1_{\mathrm{prod}}(\T^d)\) be the completion of
\(\mathcal T_d\) in the norm
\[
 \|g\|_{H^1_{\mathrm{prod}}}
   =\sum_{\omega\in\{+,-\}^d}\|P_\omega g\|_1 .
\]
For \(d=2\) this is the norm used by Cotlar and Sadosky~\cite{CS}.
With \(\mathrm{BMO}_{\mathrm{prod}}=(H^1_{\mathrm{prod}})^*\), define
\[
 \BMOA(\T^d)=H^2(\T^d)\cap\mathrm{BMO}_{\mathrm{prod}}(\T^d),
 \qquad \VMOA(\T^d)=\overline{\mathcal P_d}^{\,\BMOA(\T^d)} .
\]

For \(b\in H^2(\T^d)\) we have
\begin{equation}\label{eq:pre-N-duality}
 \sup_{\substack{g\in\mathcal T_d\\\|g\|_{H^1_{\mathrm{prod}}}\leq1}}
          |(g,b)|
 =\sup_{\substack{f\in\mathcal P_d\\\|f\|_1\leq1}}|(f,b)|
 =N(b).
\end{equation}

Let \(Y=\{\Phi\in L^\infty(\T^d)\mid P_+\Phi=0\}\).
If \(\Phi\) is a bounded symbol of \(\B_b\), then all such
symbols form the coset \(\Phi+Y\).
By \eqref{eq:pre-N-duality}, the map
\[
 \widetilde P_+\colon L^\infty(\T^d)/Y\longrightarrow\BMOA(\T^d),
 \qquad \widetilde P_+(\Phi+Y)=P_+\Phi,
\]
is an isometric isomorphism, since the quotient norm of
\(\Phi+Y\) is \(N(P_+\Phi)\).
The subspace \(Y\) is weak-* closed and translation invariant,
so \(Y+C(\T^d)\) is closed in \(L^\infty(\T^d)\) by Rudin's
theorem~\cite[Theorem~3.3]{Rudin}. Hence \(P_+C(\T^d)\) is closed in \(\BMOA(\T^d)\)
as the image of the closed subspace \((Y+C(\T^d))/Y\) under
this isometry. Since \(N(P_+g)\leq\|g\|_\infty\) for \(g\in C(\T^d)\)
and \(P_+\mathcal T_d=\mathcal P_d\), uniform approximation by
trigonometric polynomials gives
\begin{equation}\label{eq:continuous}
 \BMOA(\T^d)=P_+L^\infty(\T^d),\qquad
 \VMOA(\T^d)=P_+C(\T^d).
\end{equation}

The map \(b\mapsto\B_b\) is continuous on \(\BMOA\)
and takes polynomials to finite-rank forms. Hence \(\K\) is
closed in \(\BMOA\) and contains \(\VMOA\). For any bounded
symbol \(\Phi\) of \(\B_b\) we have
\[
 \|\B_b\|_{\mathrm{ess}}\leq\dist_N(b,\VMOA)=\dist_\infty\bigl(\Phi,Y+C(\T^d)\bigr).
\]

\subsection{Fej\'er approximation of symbols and Hankel forms}

Let \(K_n(w)=n^{-1}|\sum_{r=0}^{n-1}w^r|^2\) and
\(K_n^d(t)=\prod_{j=1}^d K_n(t_j)\). The product Fej\'er mean
\[
 (\sigma_n^d f)(z)=\int_{\T^d}K_n^d(t)f(z\overline t)\,dm(t)
\]
is contractive on \(L^1(\T^d)\)~\cite[Lemma~5.21, p.~127]{DGMS}.
For \(b\in H^2(\T^d)\) and \(f\in\mathcal P_d\) with \(\|f\|_1\leq1\),
symmetry of the kernel gives
\[
 (f,\sigma_n^d b)=(\sigma_n^d f,b)\longrightarrow(f,b).
\]
The middle term has modulus at most \(N(b)\) by \eqref{eq:pre-N-duality},
while \(|(f,b)|\leq\liminf_n N(\sigma_n^d b)\). Taking suprema gives,
even when \(N(b)=\infty\),
\begin{equation}\label{eq:means-N}
 N(\sigma_n^d b)\leq N(b),\qquad \lim_{n\to\infty}N(\sigma_n^d b)=N(b).
\end{equation}

The matrix of \(\B_{\sigma_n^d b}\) is \(H_{\beta_n}\), where
\(\beta_n(\kappa)=\widehat{K_n^d}(\kappa)\beta(\kappa)
=\beta(\kappa)\prod_{j=1}^d(1-\kappa_j/n)_+\).
For \(t\in\T^d\) let \(U_t\) be the diagonal unitary
\((U_tx)_\kappa=t^\kappa x_\kappa\) on \(\ell^2(\N_0^d)\).
For bounded \(H_\beta\), integrating the entries
\(t^{\kappa+\lambda}\beta(\kappa+\lambda)\) of \(U_tH_\beta U_t\)
against \(K_n^d\) gives the rotation formula of Li and
Wang~\cite[Proposition~5.1, (5.3)]{LW},
\begin{equation}\label{eq:pre-fejer-operator}
 H_{\beta_n}=\int_{\T^d}K_n^d(t)\,U_t H_\beta U_t\,dm(t),\qquad
 \|\B_{\sigma_n^d b}\|\leq\|\B_b\|.
\end{equation}
The integral is understood in the weak operator topology.

For a compact operator \(A\), let \(s_j(A)\) be the eigenvalues of
\(|A|=(A^*A)^{1/2}\), counted with multiplicity.
The Schatten class \(\Sp\) consists of those \(A\) for which
\[
 \|A\|_{\Sp}=\Bigl(\sum_{j\geq1}s_j(A)^p\Bigr)^{1/p}<\infty,
 \qquad 0<p<\infty.
\]
Let \(X\) be the compact operators with the operator norm or
\(\Sp\) with \(1\leq p<\infty\). The map \(t\mapsto U_tAU_t\) is
continuous in \(X\) for a finite matrix \(A\), hence for every
\(A\in X\) by density and unitary invariance. For \(H_\beta\in X\),
\eqref{eq:pre-fejer-operator} now gives
\[
 \|H_{\beta_n}-H_\beta\|_X
 \leq\int_{\T^d} K_n^d(t)\|U_tH_\beta U_t-H_\beta\|_X\,dm(t)
 \longrightarrow0.
\]
In particular,
\begin{equation}\label{eq:means-convergence}
 \begin{aligned}
 \|\B_{\sigma_n^d b}-\B_b\|&\longrightarrow0
    &&\text{if }\B_b\text{ is compact},\\
 \|\B_{\sigma_n^d b}-\B_b\|_{\Sp}&\longrightarrow0
    &&\text{if }\B_b\in\Sp,\quad 1\leq p<\infty .
 \end{aligned}
\end{equation}

\subsection{Extension to additional variables}\label{sec:adjoin}

Denote the matrix of \(\B_f\) by \(H(f)=(\overline{\widehat f(\kappa+\lambda)})_{\kappa,\lambda\in\N_0^d}\).

Let \(r\geq1\). Write each point of \(\T^{d+r}\) as \((z,w)\), where
\[
 z=(z_1,\ldots,z_d)\in\T^d,
 \qquad
 w=(w_1,\ldots,w_r)\in\T^r.
\]
For \(q\in\mathcal P_d\) and \(h\in\mathcal P_{d+r}\), define
\[
 \widetilde q(z,w)=q(z),
 \qquad
 (Eh)(z)=\int_{\T^r}h(z,w)\,dm(w).
\]
Since \(\|Eh\|_1\leq\|h\|_1\), \(E\widetilde f=f\) and
\(\|\widetilde f\|_1=\|f\|_1\) for \(f\in\mathcal P_d\),
\eqref{eq:pre-N-duality} gives
\[
 N(\widetilde q)=\sup_{\substack{h\in\mathcal P_{d+r}\\\|h\|_1\leq1}}|(Eh,q)|
 =\sup_{\substack{f\in\mathcal P_d\\\|f\|_1\leq1}}|(f,q)|=N(q).
\]
For \(\alpha,\lambda\in\N_0^d\) and \(\mu,\nu\in\N_0^r\),
\[
 H(\widetilde q)_{(\alpha,\mu),(\lambda,\nu)}
 =\delta_{\mu,0}\delta_{\nu,0}H(q)_{\alpha,\lambda}.
\]
Thus, with \(P_0e_\mu=\delta_{\mu,0}e_0\),
\[
 H(\widetilde q)=H(q)\otimes P_0,\qquad
 \|\B_{\widetilde q}\|_{\Sp}=\|\B_q\|_{\Sp}\quad(0<p<\infty).
\]

\subsection{Nehari estimates and weak factorization}

The weak product \(\W=H^2(\T^d)\odot H^2(\T^d)\) and its norm are defined by
\[
 \begin{aligned}
 \W&=\Bigl\{h\in H^1(\T^d)\;\Bigm|\;
 h=\textstyle\sum_{j\geq1}f_jg_j,\quad
 f_j,g_j\in H^2(\T^d),\quad
 \textstyle\sum_{j\geq1}\|f_j\|_2\|g_j\|_2<\infty\Bigr\},\\
 \|h\|_{\W}&=\inf\Bigl\{\textstyle\sum_{j\geq1}\|f_j\|_2\|g_j\|_2\;\Bigm|\;
 h=\textstyle\sum_{j\geq1}f_jg_j,\quad f_j,g_j\in H^2(\T^d)\Bigr\},
 \qquad h\in\W .
 \end{aligned}
\]
The series \(\sum_j f_jg_j\) converges absolutely in \(H^1\)
and gives a weak factorization of \(h\).
The space \(\W\) is complete~\cite[Theorem~2.1]{AHMR}, and
\(\|h\|_1\leq\|h\|_{\W}\), with equality for \(d=1\).

\begin{proposition}\label{prop:equivalence}
For each fixed \(d\), the following conditions are equivalent.
\begin{partslist}
\item\label{prop:equivalence:1} The estimate \eqref{eq:intro-nehari-estimate} holds.
\item\label{prop:equivalence:2} Every bounded Hankel form on \(H^2(\T^d)\) has a bounded symbol.
\item\label{prop:equivalence:3} Every compact Hankel form on \(H^2(\T^d)\) has a continuous symbol.
\item\label{prop:equivalence:4} \(\W=H^1(\T^d)\).
\end{partslist}
\end{proposition}

\begin{proof}
\emph{\eqref{prop:equivalence:1} implies \eqref{prop:equivalence:2}
and \eqref{prop:equivalence:3}.}
Let \(\B_b\) be bounded. As in
\cite[pp.~11--12, (5.5)]{LW}, we use \eqref{eq:means-N} and
\eqref{eq:pre-fejer-operator} to obtain
\[
 N(b)=\lim_n N(\sigma_n^d b)\leq C_d\|\B_b\|.
\]
For a compact form we can apply \eqref{prop:equivalence:1} to the differences
\(\sigma_n^d b-\sigma_m^d b\). By \eqref{eq:means-convergence}
the means are Cauchy in \(\BMOA\). Since \(\|v\|_2\leq N(v)\) and
\(\sigma_n^d b\to b\) in \(L^2\), their limit in \(\BMOA\) is \(b\).
It follows from \eqref{eq:continuous} that \(b\in\VMOA=P_+C(\T^d)\).

\emph{Either \eqref{prop:equivalence:2} or \eqref{prop:equivalence:3}
implies \eqref{prop:equivalence:1}.}
The spaces of bounded and compact Hankel matrices are closed
in operator norm. Under \eqref{prop:equivalence:2}, \(b\mapsto\B_b\) is a
bounded conjugate-linear bijection from \(\BMOA\) onto the
bounded Hankel forms. Under \eqref{prop:equivalence:3} it maps \(\VMOA\) bijectively
onto the compact Hankel forms. In either case the bounded
inverse theorem yields \eqref{prop:equivalence:1}, since polynomials give finite-rank forms.

\emph{\eqref{prop:equivalence:1} implies \eqref{prop:equivalence:4}.}
By weak product duality
\cite[Theorem~2.5(2)]{AHMR}, each \(\ell\) in the unit ball
of \(\W^*\) has the form \(\ell(h)=(h,b)\) on \(\mathcal P_d\),
with \(b\in H^2\) and \(\|\B_b\|\leq1\). Hence \(N(b)\leq C_d\).
Taking the supremum over \(\ell\) gives
\(\|h\|_{\W}\leq C_d\|h\|_1\) on \(\mathcal P_d\).
Completeness of \(\W\) and density of \(\mathcal P_d\) in \(H^1\)
give \eqref{prop:equivalence:4}.

\emph{\eqref{prop:equivalence:4} implies \eqref{prop:equivalence:1}.}
The inclusion \(\W\hookrightarrow H^1\)
has a bounded inverse. Thus for \(h,p\in\mathcal P_d\),
\[
 |(h,p)|\leq\|h\|_{\W}\|\B_p\|
 \leq C_d\|h\|_1\|\B_p\|.
\]
Taking the supremum over \(\|h\|_1\leq1\) gives \eqref{prop:equivalence:1}.
\end{proof}

\subsection{A recursive construction on the bidisc}\label{sec:recursion}

We seek polynomials for which the \(L^1\) norm tends to zero
while the \(L^2\) norm stays close to one and the Hankel norm remains
bounded. The recursion below uses two dilations with disjoint Fourier
supports. Orthogonality controls the \(L^2\) norm, and cancellation
between the dilates decreases the \(L^1\) norm. To control the Hankel
norm we use two weighted norms, one for each operation in the recursion.

For any integer \(q>1\), orthogonality gives
\(\|zw^q+z^qw\|_2^2=2\), whereas
\[
 \frac12\|zw^q+z^qw\|_1
 =\frac12\int_{\T}|1+\zeta|\,dm(\zeta)=\frac2\pi<1.
\]
For a semicircle \(I\subset\T\), set \(F_q(z,w,\xi)=\chi_I(\xi)(zw^q+z^qw)\)
on \(\T^3\). Since \(m(I)=1/2\), Fubini's theorem gives
\(\|F_q\|_1=2/\pi\) and \(\|F_q\|_2=1\).
To reproduce this behavior asymptotically on the bidisc, we replace the indicator
by a trigonometric polynomial in \(z\overline w\). A common dilation
of the other factors separates their frequencies from those of the
polynomial.
Let \(I_0=\{e^{2\pi it}\mid-1/4\leq t<1/4\}\). For an even
integer \(\nu\geq4\), define
\[
 h_\nu=K_{\nu/2}*\chi_{I_0},\qquad
 \ph=K_\nu*K_\nu*h_\nu .
\]
Both functions take values in \([0,1]\), have integral \(1/2\)
and have degree less than \(\nu/2\). The two factors \(K_\nu\)
arise in the Hankel norm estimate, one from averaging in each variable.
In fact,
\[
 \widehat{\ph}(j)=(1-|j|/\nu)_+^2(1-2|j|/\nu)_+
                     \widehat{\chi_{I_0}}(j).
\]
Set \(\lambda_0(\nu)=\nu\) and \(P_{0,\nu}(z,w)=zw\). For \(k\geq0\), define
\begin{equation}\label{eq:rec}
 \begin{aligned}
 \lambda_{k+1}(\nu)&=\nu\lambda_k(\nu)^2,\\
 P_{k+1,\nu}(z,w)&=\ph(z\overline w)
 \bigl[\Pm(z^\nu,w^{\nu\lambda_k(\nu)})+\Pm(z^{\nu\lambda_k(\nu)},w^\nu)\bigr].
 \end{aligned}
\end{equation}
Although \(\ph(z\overline w)\) contains negative powers, every
\(P_{k,\nu}\) is an analytic polynomial divisible by \(zw\).
Indeed, before multiplication by \(\ph\) both exponents are at
least \(\nu\), and multiplication changes them by less than \(\nu/2\).
Since \(\chi_{I_0}\) is even almost everywhere, the polynomials
are symmetric in \(z,w\) and have real coefficients.

For \(S_k=\supp\widehat P_{k,\nu}\), symmetry gives the common degree in \(z\) and \(w\),
\[
 d_k:=\deg_z\Pm=\max_{(i,j)\in S_k}i=\max_{(i,j)\in S_k}j=\deg_w\Pm.
\]
We have \(3d_0<\lambda_0(\nu)\). If \(3d_k<\lambda_k(\nu)\), then
\[
 3d_{k+1}\leq 3\nu\lambda_k(\nu) d_k+3(\nu/2-1)
 \leq \nu\lambda_k(\nu)(\lambda_k(\nu)-1)+3(\nu/2-1)<\lambda_{k+1}(\nu).
\]
Before multiplication by \(\ph\), one exponent is at least
\(\nu\lambda_k(\nu)\). Hence the successive supports satisfy
\begin{equation}\label{eq:shell}
 \lambda_k(\nu)<\max(i,j)<\lambda_{k+1}(\nu)/3,\qquad (i,j)\in S_{k+1}.
\end{equation}
For \(n\geq2\) put \(p_n=P_{n,2n^4}\).

\subsection{Averaging over roots and the \texorpdfstring{\(L^2\)}{L2} norm}\label{sec:integral}
For even \(\nu\geq4\) and \(k\geq0\), define
\[
 \Xk(z,w)=\Pm(z,w^{\lambda_k(\nu)}),\qquad
 \Yk(z,w)=\Pm(z^{\lambda_k(\nu)},w).
\]
Then \eqref{eq:rec} takes the form
\[
 P_{k+1,\nu}(z,w)=\ph(z\overline w)
 \bigl[\Xk(z^\nu,w^\nu)+\Yk(z^\nu,w^\nu)\bigr].
\]
Since \(\Pm\) is divisible by \(zw\) and \(3d_k<\lambda_k(\nu)\),
\[
 \begin{aligned}
 \supp\widehat X_{k,\nu}&=\{(i,\lambda_k(\nu) j)\mid(i,j)\in S_k\}
     \subseteq[1,d_k]\times[\lambda_k(\nu),\infty),\\
 \supp\widehat Y_{k,\nu}&=\{(\lambda_k(\nu) i,j)\mid(i,j)\in S_k\}
     \subseteq[\lambda_k(\nu),\infty)\times[1,d_k].
 \end{aligned}
\]
Consequently, by orthogonality and Haar invariance,
\[
 (\Xk,\Yk)=0,\qquad\|\Xk\|_r=\|\Yk\|_r=\|\Pm\|_r\quad(r=1,2).
\]

For \(x\in\T\) and \(\ell\in\N_+\), define
\[
 \mu_{\ell,x}=\frac1\ell\sum_{\zeta^\ell=x}\delta_\zeta .
\]
For \(x=e^{it}\) and \(j\in\Z\), the geometric sum gives
\begin{equation}\label{eq:roots}
 \int_\T\zeta^j\,d\mu_{\ell,x}(\zeta)
 =\frac1\ell\sum_{s=0}^{\ell-1}e^{ij(t+2\pi s)/\ell}
 =\begin{cases}
 x^{j/\ell},&j\in\ell\Z,\\
 0,&j\notin\ell\Z.
 \end{cases}
\end{equation}
Thus \(\int u\,d\mu_{\ell,x}=\widehat u(0)\) whenever
\(u\) is a trigonometric polynomial of degree less than \(\ell\).
The substitution \(\theta=(t+2\pi s)/\ell\) on the \(\ell\) arcs gives
\begin{equation}\label{eq:haar-roots}
 \int_\T\int_\T f(\zeta)\,d\mu_{\ell,x}(\zeta)\,dm(x)=\int_\T f\,dm,
 \qquad f\in C(\T).
\end{equation}

\begin{lemma}\label{lem:l2}
For even \(\nu\geq4\) and \(k\geq0\),
\begin{equation}\label{eq:integrals}
 \begin{aligned}
 \|P_{k+1,\nu}\|_1&=\tfrac12\|\Xk+\Yk\|_1,\\
 \|P_{k+1,\nu}\|_2^2&=2\|\ph\|_2^2\|\Pm\|_2^2 .
 \end{aligned}
\end{equation}
In particular, \(\|\Pm\|_2\leq1\) and \(1-\|p_n\|_2^2=O(n^{-1})\).
\end{lemma}

\begin{proof}
For \(r=1,2\) we have \(\deg(\ph^r)<\nu\) and \(\ph\geq0\).
Applying \eqref{eq:roots} in \(z\) for each fixed \(w\), we obtain
\[
 \frac1{\nu^2}\sum_{\substack{z^\nu=x\\w^\nu=y}}\ph(z\overline w)^r
 =\frac1\nu\sum_{w^\nu=y}\widehat{\varphi_\nu^r}(0)=\|\ph\|_r^r.
\]
Thus two applications of \eqref{eq:haar-roots} give
\[
 \begin{aligned}
 \|P_{k+1,\nu}\|_r^r
 &=\int_{\T^2}\frac1{\nu^2}\sum_{\substack{z^\nu=x\\w^\nu=y}}
 |P_{k+1,\nu}(z,w)|^r\,dm(x,y)\\
 &=\|\ph\|_r^r\int_{\T^2}|\Xk(x,y)+\Yk(x,y)|^r\,dm(x,y).
 \end{aligned}
\]
Since \(\|\ph\|_1=1/2\) and \(\Xk\perp\Yk\), this proves
\eqref{eq:integrals}. For the first iterate,
\(\|P_{1,\nu}\|_1=\tfrac12\|zw^\nu+z^\nu w\|_1=2/\pi\).
Since \(0\leq\ph\leq1\), iteration gives
\[
 \|\Pm\|_2^2=(2\|\ph\|_2^2)^k\leq1.
\]
To estimate the loss at each step, use
\(\lvert\widehat{\chi_{I_0}}(j)\rvert\leq1/(\pi|j|)\) for \(j\ne0\) and
\(0\leq1-(1-|j|/\nu)_+^2(1-2|j|/\nu)_+\leq\min(1,4|j|/\nu)\).
Parseval's identity gives
\[
 \|\ph-\chi_{I_0}\|_2^2\leq\sum_{j\ne0}\frac{\min(1,4|j|/\nu)^2}{\pi^2 j^2}=O(\nu^{-1}).
\]
Since \(1-2\|\ph\|_2^2\leq
2\|\chi_{I_0}-\ph\|_2\|\chi_{I_0}+\ph\|_2=O(\nu^{-1/2})\), we obtain
\[
 0\leq1-\|p_n\|_2^2=1-(2\|\varphi_{2n^4}\|_2^2)^n
 \leq n(1-2\|\varphi_{2n^4}\|_2^2)=O(n^{-1}).\qedhere
\]
\end{proof}

\subsection{Mixed moments and decay of the \texorpdfstring{\(L^1\)}{L1} norm}\label{sec:decay}
To estimate the decrease in the \(L^1\) norm from \(\Pm\)
to \(P_{k+1,\nu}\), we use \eqref{eq:integrals} and the identities
\(\|\Xk\|_1=\|\Yk\|_1=\|\Pm\|_1\) to obtain
\[
 \begin{aligned}
 \|\Pm\|_1-\|P_{k+1,\nu}\|_1
 &=\frac12\bigl(\|\Xk\|_1+\|\Yk\|_1-\|\Xk+\Yk\|_1\bigr)\\
 &=\frac12\int_{\T^2}
 \bigl(|\Xk|+|\Yk|-|\Xk+\Yk|\bigr)\,dm.
 \end{aligned}
\]
We estimate this integral from below using the following mixed moments.

\begin{lemma}\label{lem:mixed}
For every even \(\nu\geq4\) and every \(k\geq0\),
\begin{align}
 \int_{\T^2}|\Xk\Yk|\,dm&\geq\tfrac19\|\Pm\|_1^2,\label{eq:mixlo}\\
 \int_{\T^2}|\Xk|^2|\Yk|\,dm&\leq3\|\Pm\|_2^2\|\Pm\|_1 .\label{eq:mixhi}
\end{align}
Estimate \eqref{eq:mixhi} also holds with \(\Xk\) and \(\Yk\) interchanged.
\end{lemma}

\begin{proof}
Fix \(x\in\T\) and let \(u\) be an analytic polynomial of degree at most \(d_k\).
By \eqref{eq:roots}, \(m\) and \(\mu_{\lambda_k(\nu),x}\) agree on trigonometric
polynomials of degree less than \(\lambda_k(\nu)\), in particular on \(|u|^2\).
Let \(V_k=2K_{2d_k}-K_{d_k}\). Since \(\widehat V_k(j)=1\) for
\(|j|\leq d_k\) and \(V_k(t\bar\zeta)u(\zeta)\) has degree less than
\(3d_k<\lambda_k(\nu)\) in \(\zeta\), we have
\[
 u(t)=\int_\T V_k(t\bar\zeta)u(\zeta)\,dm(\zeta)
     =\int_\T V_k(t\bar\zeta)u(\zeta)\,d\mu_{\lambda_k(\nu),x}(\zeta).
\]
For \(\sigma,\tau\in\{m,\mu_{\lambda_k(\nu),x}\}\), the majorant
\(2K_{2d_k}+K_{d_k}\) of \(|V_k|\) has integral \(3\) against
\(\tau\), even after rotation. Thus
\[
 \int_\T |u|\,d\tau
 \leq\int_\T |u(\zeta)|\int_\T |V_k(t\bar\zeta)|\,d\tau(t)\,d\sigma(\zeta)
 \leq3\int_\T |u|\,d\sigma.
\]
Interchanging the measures and using the identity for \(|u|^2\), we obtain
\begin{equation}\label{eq:sampling}
 \tfrac13\|u\|_1\leq\int_\T |u|\,d\mu_{\lambda_k(\nu),x}\leq3\|u\|_1,
 \qquad \int_\T |u|^2\,d\mu_{\lambda_k(\nu),x}=\|u\|_2^2 .
\end{equation}

For \(i,j\in\{1,2\}\) and \(x,y\in\T\), the average over the \(\lambda_k(\nu)\)-th roots factors as
\[
 \begin{aligned}
 &\frac1{\lambda_k(\nu)^2}\sum_{\substack{z^{\lambda_k(\nu)}=x\\w^{\lambda_k(\nu)}=y}}
 |\Xk(z,w)|^i|\Yk(z,w)|^j\\
 &\quad=\left(\int_\T|\Pm(z,y)|^i\,d\mu_{\lambda_k(\nu),x}(z)\right)
 \left(\int_\T|\Pm(x,w)|^j\,d\mu_{\lambda_k(\nu),y}(w)\right).
 \end{aligned}
\]
Applying \eqref{eq:sampling} to the two factors and then \eqref{eq:haar-roots}
in each variable gives
\[
 \begin{aligned}
 \int_{\T^2}|\Xk\Yk|\,dm
 &\geq\tfrac19\int_{\T^2}\|\Pm(\cdot,y)\|_1\|\Pm(x,\cdot)\|_1\,dm(x,y)
 =\tfrac19\|\Pm\|_1^2,\\
 \int_{\T^2}|\Xk|^2|\Yk|\,dm
 &\leq3\int_{\T^2}\|\Pm(\cdot,y)\|_2^2\|\Pm(x,\cdot)\|_1\,dm(x,y)
 =3\|\Pm\|_2^2\|\Pm\|_1.
 \end{aligned}
\]
Interchanging \(z\) and \(w\) gives the remaining bound.
\end{proof}

\begin{lemma}\label{lem:l1}
For every even \(\nu\geq4\) and \(k\geq0\),
\(\|P_{k,\nu}\|_1\leq(1+k/972)^{-1/2}\).
\end{lemma}

\begin{proof}
Define
\[
 \begin{aligned}
 \Uk&=|\Xk|+|\Yk|,\qquad \Tk=|\Xk+\Yk|,\\
 \Gk&=\tfrac12(\Uk^2-\Tk^2)=|\Xk\Yk|-\operatorname{Re}(\Xk\overline{\Yk}).
 \end{aligned}
\]
By orthogonality and \eqref{eq:mixlo},
\[
 \int_{\T^2}\Gk\,dm=\int_{\T^2}|\Xk\Yk|\,dm\geq\tfrac19\|\Pm\|_1^2.
\]
Since \(0\leq\Gk\leq2|\Xk\Yk|\), \eqref{eq:mixhi} gives
\[
 \begin{aligned}
 \int_{\T^2}\Uk\Gk\,dm
 &\leq2\int_{\T^2}\bigl(|\Xk|^2|\Yk|+|\Yk|^2|\Xk|\bigr)\,dm\\
 &\leq12\|\Pm\|_2^2\|\Pm\|_1\leq12\|\Pm\|_1.
 \end{aligned}
\]
Now \(\Gk\leq\Uk(\Uk-\Tk)\), so the Cauchy--Schwarz inequality yields
\[
 \begin{aligned}
 \frac{\|\Pm\|_1^4}{81}
 &\leq\left(\int_{\T^2}\Gk\,dm\right)^2\\
 &\leq\int_{\T^2}(\Uk-\Tk)\,dm\int_{\T^2}\Uk\Gk\,dm\\
 &\leq24\|\Pm\|_1\bigl(\|\Pm\|_1-\|P_{k+1,\nu}\|_1\bigr).
 \end{aligned}
\]
Consequently, using \((1-t)^{-2}\geq1+2t\) for \(0\leq t<1\), we obtain
\[
 \|P_{k+1,\nu}\|_1\leq\|\Pm\|_1
 \left(1-\frac{\|\Pm\|_1^2}{1944}\right),\qquad
 \|P_{k+1,\nu}\|_1^{-2}\geq\|\Pm\|_1^{-2}+\frac1{972}.
\]
Summing and using \(\|P_{0,\nu}\|_1=1\) proves the claim.
\end{proof}

\subsection{Two weights for the Hankel norm}\label{sec:hankelnorm}

Although \(\Xk\) and \(\Yk\) have disjoint Fourier supports,
the pairings \((fg,\Xk)\) and \((fg,\Yk)\) may involve the same
Fourier coefficients of \(f\) and \(g\). Indeed, since
\[
 \deg_z\Xk=\deg_w\Yk=d_k,
\]
a product \(\widehat f(i,j)\widehat g(r,s)\) can contribute to
\((fg,\Xk)\) only if \(i+r\leq d_k\), and to \((fg,\Yk)\) only
if \(j+s\leq d_k\). Consequently, a Fourier coefficient of either
\(f\) or \(g\) can occur in both pairings only if its index belongs
to \(\{0,\ldots,d_k\}^2\).

Estimating the two pairings separately and applying the triangle
inequality would introduce a factor of \(2\) at each iteration.
To avoid this loss, we decompose the Fourier coefficients into
residue classes modulo \(\lambda_k(\nu)\) in the dilated variable and
apply the Cauchy--Schwarz inequality to both families of residue
classes simultaneously. The two weights introduced below allow us
to control the combined contribution of these families.

Set \(a_0=1\), \(a_i=2\) for \(i\geq1\),
and define
\[
 \omega_\times(i,j)=a_i a_j,\qquad
 \omega_+(i,j)=a_i+a_j .
\]
Then we have
\[
 \bigl(\omega_\times(i,j),\omega_+(i,j)\bigr)
 =
 \begin{cases}
 (1,2), & i=j=0,\\
 (2,3), & ij=0,\quad i+j>0,\\
 (4,4), & i,j\geq1.
 \end{cases}
\] For \(\diamond\in\{\times,+\}\) let
\[
 \|f\|_\diamond^2
    =\sum_{i,j\geq0}\omega_\diamond(i,j)|\widehat f(i,j)|^2,
 \qquad
 C_\diamond(p)=\sup_{f,g\ne0}
 \frac{|(fg,p)|}{\|f\|_\diamond\|g\|_\diamond},
\]
where \(f,g\in\mathcal P_2\). We estimate the sum of the
two dilates with the weight \(\omega_+\). After dilation by
\(\nu\), multiplication by \(\ph(z\overline w)\) allows us to
return to the weight \(\omega_\times\).

\begin{lemma}\label{lem:dil}
If \(p\in\mathcal P_2\) has degree at most \(d\) in each
variable and \(q>2d\) is an integer, then
\[
 C_+\bigl(p(z,w^q)+p(z^q,w)\bigr)\leq C_\times(p).
\]
\end{lemma}

\begin{proof}
 Take \(J=\{-d,\ldots,q-d-1\}\), so that
\([-d,d]\cap\Z\subseteq J\cap(-J)\). For \(r\in J\) write
\[
 f_r(z,w)=\sum_{\substack{0\leq i\leq d\\j\geq0}}
      \widehat f(i,qj+r)z^iw^j,\qquad
 g_{-r}(z,w)=\sum_{\substack{0\leq i\leq d\\j\geq0}}
      \widehat g(i,qj-r)z^iw^j .
\]
Coefficients with a negative index are understood to be zero.
 Consequently
\[
 \widehat{fg}(a,qb)
 =\sum_{r\in J}\sum_{i=0}^a\sum_{j=0}^b
   \widehat f(i,qj+r)\widehat g(a-i,q(b-j)-r)
 =\sum_{r\in J}\widehat{f_rg_{-r}}(a,b)
\]
for \(0\leq a,b\leq d\), and hence
\[
 (fg,p(z,w^q))=\sum_{r\in J}(f_rg_{-r},p).
\]
If \(0\leq \ell\leq d\), the representation \(\ell=qj+r\), \(r\in J\),
has \(j=0\). For \(\ell>d\) we use \(a_j\leq2\). It follows that
\[
 \sum_{r\in J}\|f_r\|_\times^2
 \leq \sum_{i,\ell\geq0}\omega_1(i,\ell)|\widehat f(i,\ell)|^2,
 \qquad \omega_1(i,\ell)=\chi_{\{i\leq d\}}a_i(1+\chi_{\{\ell>d\}}).
\]
The same estimate holds for \(g\), since \(-J\) also contains
\(-d,\ldots,d\). The pairing with \(p(z^q,w)\) gives
\(\omega_2(i,\ell)=\omega_1(\ell,i)\).

For \(i,\ell\leq d\) we have \(\omega_1+\omega_2=a_i+a_\ell\).
If \(i\leq d<\ell\), then \(\omega_1+\omega_2=2a_i\leq a_i+a_\ell\),
and similarly for \(\ell\leq d<i\). Both terms vanish if
\(i,\ell>d\). Summing the squared norms over both families of
residue classes therefore gives at most \(\|f\|_+^2\) for \(f\)
and \(\|g\|_+^2\) for \(g\). Applying Cauchy--Schwarz inequality to the two sums together gives
\[
 \bigl|(fg,p(z,w^q)+p(z^q,w))\bigr|
 \leq C_\times(p)\|f\|_+\|g\|_+ .\qedhere
\]
\end{proof}

The change of weight on the axes involves the constant term
of a one-variable polynomial. If \(0\leq h\leq1\) on \(\T\)
and \(\int h\,dm=1/2\), then for \(u\in\mathcal P_1\),
\begin{equation}\label{eq:jensen}
 3\int_\T h|u|^2\,dm\leq4\|u\|_2^2-2|u(0)|^2.
\end{equation}
Indeed, concavity gives \(\log(4-3h)\geq(1-h)\log4\).
For \(u\ne0\), Jensen's formula therefore yields
\[
 \int_\T(4-3h)|u|^2\,dm
 \geq \exp\left(\int_\T\log\bigl((4-3h)|u|^2\bigr)\,dm\right)
 \geq2|u(0)|^2 .
\]

\begin{lemma}\label{lem:factor}
If \(Q\in\mathcal P_2\) is divisible by \(zw\), then
\[
 C_\times\bigl(\ph(z\overline w)Q(z^\nu,w^\nu)\bigr)\leq C_+(Q).
\]
\end{lemma}

\begin{proof}
Fix \(f,g\in\mathcal P_2\).
Let \(I,J\) be intervals of \(\nu\) consecutive integers containing \(0\).
Write each \((m,n)\in\N_0^2\) uniquely as
\((\nu i+r,\nu j+s)\) with \(r\in I\) and \(s\in J\).
Since \(r,s<\nu\), we have \(i,j\geq0\). Define
\[
 \Cf(u,v)=\sum_{i,j\geq0}f_{ij}(z,w)u^iv^j,\qquad
 f_{ij}(z,w)=\sum_{r\in I,\,s\in J}
 \widehat f(\nu i+r,\nu j+s)z^rw^s,
\]
where \(\widehat f(m,n)=0\) if \(m<0\) or \(n<0\).
Define \(\Cg\) in the same way using \(g\) and the intervals
\(-I,-J\). Then
\(\Cf(z^\nu,w^\nu)=f(z,w)\) and
\(\Cg(z^\nu,w^\nu)=g(z,w)\).

We first prove
\begin{equation}\label{eq:lift}
 \int_{\T^2}h_\nu(z\overline w)\|\Cf\|_+^2\,dm(z,w)
 \leq\|f\|_\times^2.
\end{equation}
For fixed \(z,w\), the norm in \(u,v\) satisfies
\(\|\Cf\|_+^2=\sum_{i,j\geq0}(a_i+a_j)|f_{ij}(z,w)|^2\).
Grouping the coefficients of \(f\) by their quotients gives
\[
 \|f\|_\times^2=\sum_{i,j\geq0}W_{ij},\qquad
 W_{ij}:=\sum_{\substack{r\in I,\ s\in J\\
 \nu i+r,\,\nu j+s\geq0}}
 a_{\nu i+r}a_{\nu j+s}
 |\widehat f(\nu i+r,\nu j+s)|^2.
\]
It suffices to show that
\((a_i+a_j)\int_{\T^2}h_\nu(z\overline w)|f_{ij}|^2\,dm
\leq W_{ij}\) for each \(i,j\geq0\).

If \(i,j>0\), then \(\nu i+r,\nu j+s>0\), so
\(a_{\nu i+r}a_{\nu j+s}=4\).
Since \(h_\nu\leq1\), Parseval's identity gives
\(4\int_{\T^2}h_\nu(z\overline w)|f_{ij}|^2\,dm
\leq4\|f_{ij}\|_2^2=W_{ij}\).

If \(i>0\) and \(j=0\), the exponent \(s\) of \(w\)
in \(f_{i0}\) is nonnegative.
For fixed \(z\), \(f_{i0}(z,\cdot)\) is analytic and
\(w\mapsto h_\nu(z\overline w)\) has mean \(1/2\).
Applying \eqref{eq:jensen} in \(w\) and integrating in \(z\) gives
\[
 3\int_{\T^2}h_\nu(z\overline w)|f_{i0}|^2\,dm
 \leq4\|f_{i0}\|_2^2-2\|f_{i0}(\cdot,0)\|_2^2=W_{i0}.
\]
Indeed, Parseval's identity gives the coefficient
\(4-2\chi_{\{s=0\}}=a_{\nu i+r}a_s\)
for \(|\widehat f(\nu i+r,s)|^2\).
For \(i=0\) and \(j>0\), apply \eqref{eq:jensen} in \(z\).

Finally, write \(f_{00}=c+R\), where \(c=\widehat f(0,0)\).
Since \(R\) has frequencies in \(\N_0^2\setminus\{(0,0)\}\)
and \(h_\nu(z\overline w)\) has frequencies of the form \((k,-k)\),
\(\int_{\T^2}h_\nu(z\overline w)R\,dm=0\). Hence
\[
 2\int_{\T^2}h_\nu(z\overline w)|f_{00}|^2\,dm
 =|c|^2+2\int_{\T^2}h_\nu(z\overline w)|R|^2\,dm
 \leq |c|^2+2\|R\|_2^2\leq W_{00},
\]
since \(a_0^2=1\) and \(a_ra_s\geq2\) for every frequency
\((r,s)\) of \(R\).
Summing over \(i,j\) proves \eqref{eq:lift}.
The same argument applies to \(\Cg\) with \(-I,-J\).

For each \(I,J\), set
\[
 L_{I,J}=\int_{\T^2}h_\nu(z\overline w)
 \bigl(\Cf\Cg,Q\bigr)_{u,v}\,dm(z,w),
\]
where the inner product is taken in \(u,v\).
By the definition of \(C_+(Q)\), the Cauchy--Schwarz inequality
and \eqref{eq:lift},
\[
 |L_{I,J}|\leq C_+(Q)\int_{\T^2}h_\nu(z\overline w)
 \|\Cf\|_+\|\Cg\|_+\,dm
 \leq C_+(Q)\|f\|_\times\|g\|_\times.
\]

Since \(h_\nu\) is real,
\(h_\nu(z\overline w)=\sum_{|k|<\nu/2}
\overline{\widehat h_\nu(k)}z^{-k}w^k\).
In the expansion of \(L_{I,J}\), the factor
\(\overline{\widehat Q(i,j)\widehat h_\nu(k)}\) multiplies the sum of
\(\widehat f(m,n)\widehat g(m',n')\) over all indices for which
the quotient pairs add to \((i,j)\) and the remainder pairs
to \((k,-k)\).

Fix indices satisfying \(m+m'=\nu i+k\) and \(n+n'=\nu j-k\).
Write \(I=\{-t,\ldots,\nu-1-t\}\), \(0\leq t<\nu\), and let \(r\)
be the remainder of \(m\) in \(I\).
Since \(m'\equiv k-r\pmod\nu\), the remainders of \(m\) and \(m'\)
sum to \(k\) precisely when
\[
 k-r\in-I\quad\Longleftrightarrow\quad 0\leq r+t-k<\nu.
\]
As \(t\) varies, \(r+t\) runs through \(0,\ldots,\nu-1\) exactly
once, since \(r+t\equiv m+t\pmod\nu\).
Hence exactly \(\nu-|k|\) choices of \(I\) give remainder sum
\(k\) and quotient sum \(i\).
For \(n,n'\), replacing \(k\) by \(-k\) gives the same count
for \(J\).

Since \(I,J\) vary independently, both conditions hold for
a proportion \((1-|k|/\nu)^2\) of the \(\nu^2\) pairs.
Using \(\widehat{\ph}(k)=(1-|k|/\nu)^2\widehat h_\nu(k)\)
and the divisibility of \(Q\) by \(zw\), we obtain
\[
 \begin{aligned}
 \frac1{\nu^2}\sum_{I,J}L_{I,J}
 &=\sum_{i,j\geq1}\sum_{|k|<\nu/2}
 \widehat{fg}(\nu i+k,\nu j-k)
 \overline{\widehat Q(i,j)\widehat{\ph}(k)}\\
 &=(fg,\ph(z\overline w)Q(z^\nu,w^\nu)).
 \end{aligned}
\]
The bound on \(|L_{I,J}|\) now proves the lemma.
\end{proof}

We can now combine the three estimates for the same sequence of polynomials.
\begin{proposition}\label{prop:polynomials}
For \(p_n=P_{n,2n^4}\), \(n\geq2\), we have
\[
 \|p_n\|_2\longrightarrow1,\qquad
 \|p_n\|_1=O(n^{-1/2}),\qquad
 \|\B_{p_n}\|\leq2.
\]
\end{proposition}

\begin{proof}
The first two assertions follow from Lemmas~\ref{lem:l2}
and~\ref{lem:l1}.
For \(P_{0,\nu}=zw\) and \(f,g\in\mathcal P_2\), we have
\[
 (fg,zw)=\widehat{fg}(1,1)
 =\sum_{i,j=0}^{1}\widehat f(i,j)\widehat g(1-i,1-j).
\]
Since
\[
 \omega_\times(i,j)\omega_\times(1-i,1-j)
 =a_i a_j a_{1-i}a_{1-j}=4,
 \qquad i,j\in\{0,1\},
\]
the Cauchy--Schwarz inequality gives
\[
 \begin{aligned}
 |(fg,zw)|
 &\leq\frac12
 \left(\sum_{i,j=0}^{1}
 \omega_\times(i,j)|\widehat f(i,j)|^2\right)^{1/2}
 \left(\sum_{i,j=0}^{1}
 \omega_\times(i,j)|\widehat g(i,j)|^2\right)^{1/2}\\
 &\leq\frac12\|f\|_\times\|g\|_\times.
 \end{aligned}
\]
Equality holds for \(f=1\) and \(g=zw\).
Hence \(C_\times(P_{0,\nu})=1/2\).

By \eqref{eq:rec},
\[
 P_{k+1,\nu}(z,w)=\ph(z\overline w)
 \bigl[\Xk(z^\nu,w^\nu)+\Yk(z^\nu,w^\nu)\bigr].
\]
Since \(\Xk+\Yk\) is divisible by \(zw\) and
\(\lambda_k(\nu)>2d_k\), Lemmas~\ref{lem:factor} and~\ref{lem:dil}
yield
\[
 C_\times(P_{k+1,\nu})
 \leq C_+(\Xk+\Yk)
 \leq C_\times(\Pm).
\]
Induction therefore gives \(C_\times(\Pm)\leq1/2\)
for every \(k\geq0\).

Finally, since \(\omega_\times(i,j)\leq4\) for all
\(i,j\geq0\), we have \(\|f\|_\times\leq2\|f\|_2\).
Taking \(k=n\) and \(\nu=2n^4\), we obtain
\[
 \|\B_{p_n}\|
 \leq4C_\times(p_n)
 \leq2. \qedhere
\]
\end{proof}

\subsection{Separated Fourier supports and weak factorization}\label{sec:sequence}

To obtain a compact form and a function without weak factorization,
we use different coefficients on the same subsequence.
Let \(q_j=p_{4^j}\), \(j\geq1\). We regard these polynomials
as functions of the first two variables on \(\T^d\), \(d\geq2\).
For \(d>2\) the Hankel matrix is the direct sum of the bidisc
matrix and a zero matrix by Subsection~\ref{sec:adjoin}.
By Proposition~\ref{prop:polynomials} and interpolation with
\(\theta=2/s-1\), we have \(\|q_j\|_s\leq\|q_j\|_1^\theta\|q_j\|_2^{1-\theta}\).
It follows that
\begin{equation}\label{eq:q}
 \|q_j\|_2\longrightarrow1,\qquad
 \|q_j\|_s=O_s\bigl(2^{-j(2/s-1)}\bigr)
\quad(1\leq s<2),\qquad \|\B_{q_j}\|\leq2.
\end{equation}

\begin{proposition}\label{prop:sequence}
For \(c=(c_j)\in\ell^\infty\), let \(F_c=\sum_{j\geq1}c_jq_j\).
\begin{partslist}
\item\label{prop:sequence:1} The series converges in \(H^s(\T^d)\) for every \(1\leq s<2\).
\item\label{prop:sequence:2} \(F_c\in\W\) if and only if \(c\in\ell^2\).
\item\label{prop:sequence:3} If \(c\in\ell^2\), then \(F_c\in H^2(\T^d)\) and \(\B_{F_c}\) is compact.
\end{partslist}
\end{proposition}

\begin{proof}
Part \eqref{prop:sequence:1} follows from \eqref{eq:q}.
For \eqref{prop:sequence:2}, set
\[
 t_j=\lambda_{4^j-1}\bigl(2(4^j)^4\bigr),\qquad
 \rho(\kappa)=\max(\kappa_1,\kappa_2).
\]
By \eqref{eq:rec}, \(\lambda_k(\nu)=\nu^{2^{k+1}-1}\) is increasing
in both \(k\) and \(\nu\). Hence \eqref{eq:shell} gives
\[
 t_j<\rho(\kappa)<t_{j+1}/3,\qquad
 \kappa\in\supp\widehat q_j .
\]
In particular the \(q_j\) are orthogonal. Thus \(c\in\ell^2\)
implies \(F_c\in H^2\subset\W\).

If \(\kappa+\lambda\in\supp\widehat q_j\), then at least one of
\(\rho(\kappa)\) and \(\rho(\lambda)\) belongs to
\(I_j=[t_j/2,t_{j+1}/3]\). Define the projections \(\mathcal Q_j\)
on \(H^2(\T^d)\) by
\[
 \widehat{\mathcal Q_j u}(\kappa)
  =\chi_{I_j}(\rho(\kappa))\widehat u(\kappa).
\]
The intervals are disjoint, so the projections have mutually
orthogonal ranges. For \(u,v\in H^2\),
\[
 \begin{aligned}
 |(uv,q_j)|
 &=\bigl|\B_{q_j}(\mathcal Q_ju,v)
          +\B_{q_j}((I-\mathcal Q_j)u,\mathcal Q_jv)\bigr|\\
 &\leq2\bigl(\|\mathcal Q_ju\|_2\|v\|_2
             +\|u\|_2\|\mathcal Q_jv\|_2\bigr).
 \end{aligned}
\]
Taking the \(\ell^2\) norm over \(j\) yields
\[
 \left(\sum_j|(uv,q_j)|^2\right)^{1/2}\leq4\|u\|_2\|v\|_2.
\]
For \(h=\sum_\nu f_\nu g_\nu\in\W\), the series converges
in \(L^1\) and each \(q_j\) is a polynomial. Applying the last
estimate term by term gives
\[
 \left(\sum_j|(h,q_j)|^2\right)^{1/2}
 \leq4\sum_\nu\|f_\nu\|_2\|g_\nu\|_2 .
\]
Since
\((F_c,q_j)=c_j\|q_j\|_2^2\) and \(\|q_j\|_2\to1\),
membership of \(F_c\) in \(\W\) implies \(c\in\ell^2\).

For \eqref{prop:sequence:3}, let \(c\in\ell^2\). Applying Cauchy--Schwarz
to the tail of the pairing on polynomial products gives
\[
 \left\|\B_{F_c}-\sum_{j<k}\overline{c_j}\B_{q_j}\right\|
 \leq 4\left(\sum_{j\geq k}|c_j|^2\right)^{1/2}\longrightarrow0.
\]
Hence \(\B_{F_c}\) is a norm limit of finite-rank forms.
\end{proof}

\begin{proof}[Proof of Theorem~\ref{thm:failure}]
For \eqref{thm:failure:1}, take \(b_0=\sum_{j\geq1}q_j/j\). Since \((1/j)_{j\geq1}\in\ell^2\),
Proposition~\ref{prop:sequence}\,\eqref{prop:sequence:3} gives \(b_0\in H^2(\T^d)\)
and compactness of \(\B_{b_0}\). If \(P_+\Phi=b_0\) for some \(\Phi\in L^r\) with
\(2<r\leq\infty\), write \(1/s+1/r=1\). Then
\[
 \|q_j\|_2^2=j|(q_j,b_0)|=j|(q_j,\Phi)|
 \leq j\|\Phi\|_r\|q_j\|_s .
\]
By \eqref{eq:q} the left side tends to \(1\) and the right side
to \(0\), a contradiction.

For \eqref{thm:failure:2}, take \(F=\sum_{j\geq1}q_j\). Since \((1,1,\ldots)\in\ell^\infty\setminus\ell^2\),
Proposition~\ref{prop:sequence}\,\eqref{prop:sequence:1} and \eqref{prop:sequence:2} give \(F\in\bigcap_{1\leq s<2}H^s(\T^d)\)
and \(F\notin\W\).
\end{proof}

\subsection{Dilations and monomial shifts}\label{sec:dilation}

A dilation followed by a suitable monomial shift preserves the
Hankel norm. We use this observation to prescribe the support of
minimal norm forms and later to localize symbols on an arc.

For \(\alpha=(\alpha_1,\ldots,\alpha_d)\in\N_+^d\), write
\[
 \pi_\alpha(z)=(z_1^{\alpha_1},\ldots,z_d^{\alpha_d}),\qquad
 \alpha\kappa=(\alpha_j\kappa_j)_{j=1}^d,\qquad
 R_\alpha=\prod_{j=1}^d\{0,\ldots,\alpha_j-1\}.
\]

\begin{lemma}\label{lem:dilation}
For \(q\in\mathcal P_d\) and \(\eta\in R_\alpha\), let \(F=z^\eta(q\circ\pi_\alpha)\).
\begin{partslist}
\item\label{lem:dilation:1} \(\|\B_F\|=\|\B_q\|\).
\item\label{lem:dilation:2} If \(\eta_j=\alpha_j-1\) for every \(j\), row and column permutations
turn \(H(F)\) into a direct sum of \(\prod_{j=1}^d\alpha_j\) copies of \(H(q)\).
\end{partslist}
\end{lemma}

\begin{proof}
For \(u\in R_\alpha\), set
\[
 \gamma_j(u)=\chi_{\{u_j>\eta_j\}},\qquad
 \rho(u)=\eta-u+\alpha\gamma(u)\in R_\alpha .
\]
Since \(\rho(u)\equiv\eta-u\pmod{\alpha}\) coordinatewise,
\(\rho(\rho(u))=u\). Define the row and column permutations by
\[
 Ue_{u,\kappa}=e_{\alpha\kappa+u},\qquad V e_{v,\lambda}=e_{\alpha\lambda+\rho(v)}
 \qquad (u,v\in R_\alpha,\ \kappa,\lambda\in\N_0^d).
\]
From
\[
 F(z)=\sum_{\nu\in\N_0^d}\widehat q(\nu)z^{\alpha\nu+\eta},
 \qquad u+\rho(v)\equiv\eta\pmod\alpha\quad\Longleftrightarrow\quad u=v,
\]
we obtain
\[
 \begin{aligned}
 (U^*H(F)V)_{(u,\kappa),(v,\lambda)}
 &=\overline{\widehat F\bigl(\alpha(\kappa+\lambda)+u+\rho(v)\bigr)}\\
 &=\begin{cases}
 \overline{\widehat q(\kappa+\lambda+\gamma(u))},&u=v,\\
 0,&u\ne v.
 \end{cases}
 \end{aligned}
\]
Thus, with \(S_\gamma e_\lambda=e_{\lambda+\gamma}\),
\[
 U^*H(F)V=\bigoplus_{u\in R_\alpha}H(q)S_{\gamma(u)},\qquad
 S_\gamma^*S_\gamma=I,\qquad S_{\gamma(\eta)}=I.
\]
This proves \eqref{lem:dilation:1}, since
\[
 \|\B_F\|=\max_{u\in R_\alpha}\|H(q)S_{\gamma(u)}\|=\|H(q)\|=\|\B_q\|.
\]
For \eqref{lem:dilation:2}, if \(\eta_j=\alpha_j-1\) for all \(j\), then
\[
 \gamma(u)=0\quad(u\in R_\alpha),\qquad U^*H(F)V=\bigoplus_{u\in R_\alpha}H(q).\qedhere
\]
\end{proof}

\subsection{Hankel forms of minimal norm}\label{sec:minimal}

Taking \(g=1\) in the definition of the Hankel norm, we obtain
\[
 \|\B_p\|
 \geq\sup_{\|f\|_2\leq1}|(f,p)|
 =\|p\|_2.
\]
The polynomials in
Proposition~\ref{prop:polynomials} can be modified to attain
this bound without losing the decay of the \(L^1\) norm.

\begin{proposition}\label{prop:minimal}
There are symmetric analytic polynomials \(r_n\) on the bidisc
with real coefficients satisfying the following conditions.
\begin{partslist}
\item\label{prop:minimal:1} \(\|\B_{r_n}\|=\|r_n\|_2=1\) and \(\|r_n\|_1=O(n^{-1/2})\).
\item\label{prop:minimal:2} For any prescribed integers \(s_n\geq0\), the polynomials may be chosen with
\(\supp\widehat r_n\subset[s_n,\infty)^2\).
\end{partslist}
\end{proposition}

\begin{proof}
For any two distinct multi-indices
\((i,j),(i',j')\in\supp\widehat p_n\), we have
\[
 (i-i')(j-j')<0.
\]
We prove this for \(\Pm\) by induction on \(k\).
For \(k=0\), only \((1,1)\) occurs.
Suppose the inequality holds for \(\Pm\).
Dilating either variable preserves the inequality.
Moreover, if \((i,j)\in\supp\widehat X_{k,\nu}\) and
\((i',j')\in\supp\widehat Y_{k,\nu}\), then
\[
 i\leq d_k<\lambda_k(\nu)\leq i',\qquad
 j'\leq d_k<\lambda_k(\nu)\leq j.
\]
By \eqref{eq:rec}, each multi-index in
\(\supp\widehat P_{k+1,\nu}\)
has the form \((\nu i+\ell,\nu j-\ell)\), where
\((i,j)\in\supp\widehat X_{k,\nu}\cup\supp\widehat Y_{k,\nu}\)
and \(|\ell|<\nu/2\).
For distinct \((i,j),(i',j')\), the differences
\(\nu(i-i')+\ell-\ell'\) and \(\nu(j-j')-\ell+\ell'\)
have opposite signs since \(|\ell-\ell'|<\nu\).
For \((i,j)=(i',j')\) and \(\ell\ne\ell'\), the differences are
\(\ell-\ell'\) and \(\ell'-\ell\).
This proves the induction step.

For \(n<6\), take \(r_n=zw\).
Lemma~\ref{lem:dilation}\,\eqref{lem:dilation:1} with \(q=1\),
\(\alpha=(2,2)\) and \(\eta=(1,1)\) gives \(\|\B_{zw}\|=1\).
Fix \(n\geq6\), let \(p=p_{n^3}\) and put
\(d=\deg_z p=\deg_w p\).
Set
\[
 m=n^2,\qquad r=2d+1,\qquad
 t=r^{m+1},\qquad a=\sqrt{8/n}.
\]
Let \(b=\sum_{j=0}^{m+1}b^{(j)}\), where \(b^{(0)}=aw^t\),
\(b^{(m+1)}=az^t\) and, for \(1\leq j\leq m\),
\[
 b^{(j)}(z,w)=\frac1n p(z^{u_j},w^{v_j}),\qquad
 u_j=r^j,\quad v_j=r^{m+1-j}.
\]
The coefficients of \(b\) are real, and \(b\) is symmetric since
\(p\) is symmetric and \(u_{m+1-j}=v_j\).
Since \(zw\) divides \(p\), we have
\(\supp\widehat{b^{(j)}}\subseteq[u_j,du_j]\times[v_j,dv_j]\)
for \(1\leq j\leq m\). For \(1\leq i<j\leq m\),
\[
 du_i\leq(d/r)u_j<u_j/2,\qquad
 dv_j\leq(d/r)v_i<v_i/2.
\]
Thus the summands of \(b\) have pairwise disjoint Fourier supports.
Set \(\Lambda=\|b\|_2\).
By orthogonality, Haar invariance, Lemma~\ref{lem:l2}
and Proposition~\ref{prop:polynomials},
\[
 \begin{aligned}
 \Lambda^2&=\frac{m}{n^2}\|p\|_2^2+2a^2
 =\|p\|_2^2+\frac{16}{n}\leq4,\\
 \|b\|_1&\leq n\|p\|_1+2a=O(n^{-1/2}).
 \end{aligned}
\]
In particular, \(\Lambda\to1\).

To prove \(\|\B_b\|=\Lambda\), let \(H_j\) be the real symmetric
Hankel matrix of \(b^{(j)}\) and let \(H=\sum_{j=0}^{m+1}H_j\).
Lemma~\ref{lem:dilation}\,\eqref{lem:dilation:1} with
\(\alpha=(u_j,v_j)\) and \(\eta=0\) gives
\[
 \|H_j\|=\frac1n\|\B_p\|\leq\frac2n,\qquad 1\leq j\leq m.
\]

Taking only integer points in each interval, define
\[
 \begin{aligned}
 R_j&=[0,du_j]\times[0,dv_j],&
 L_j&=[0,u_j/2)\times[0,v_j/2) \quad(1\leq j\leq m),\\
 R_0&=\{0\}\times[0,t],&
 L_0&=\{0\}\times[0,t/2),\\
 R_{m+1}&=[0,t]\times\{0\},&
 L_{m+1}&=[0,t/2)\times\{0\}.
 \end{aligned}
\]
The entries of \(H_j\) vanish unless both indices belong to \(R_j\).
Let \(P_j\) and \(Q_j\) be the coordinate projections onto
\(L_j\) and \(R_j\setminus L_j\), respectively, and put
\(\tau_j=\|H_je_0\|_2=\|b^{(j)}\|_2\).
We claim that
\begin{equation}\label{eq:blocks}
 P_jH_jP_j=0,\qquad H_j^2P_j=\tau_j^2P_j,\qquad
 H_iH_jP_j=P_iH_jP_j=0\quad(i\ne j).
\end{equation}

For \(1\leq j\leq m\) and \(\alpha\in L_j\),
\[
 H_je_\alpha
 =\sum_{\gamma\in\supp\widehat{b^{(j)}}}
 \widehat{b^{(j)}}(\gamma)e_{\gamma-\alpha}.
\]
Each index \(\gamma-\alpha\) lies outside \(L_j\), since
\(\gamma_1-\alpha_1>u_j/2\) and
\(\gamma_2-\alpha_2>v_j/2\).
For \(i<j\), every point of \(R_i\) has first coordinate less
than \(u_j/2\). For \(i>j\), every point of \(R_i\) has second
coordinate less than \(v_j/2\).
Thus \(\gamma-\alpha\notin R_i\) for \(i\ne j\).

Applying \(H_j\) to \(e_{\gamma-\alpha}\) gives indices of the form
\(\alpha+\gamma'-\gamma\), where
\(\gamma'\in\supp\widehat{b^{(j)}}\).
If \(\gamma'\ne\gamma\), the inequality for \(\supp\widehat p\)
and the dilation by \(u_j,v_j\) imply
\[
 \gamma'_1-\gamma_1\leq-u_j
 \qquad\text{or}\qquad
 \gamma'_2-\gamma_2\leq-v_j.
\]
Hence \(\alpha+\gamma'-\gamma\) has a negative coordinate unless
\(\gamma'=\gamma\). Consequently,
\[
 H_j^2e_\alpha
 =\sum_{\gamma\in\supp\widehat{b^{(j)}}}
 |\widehat{b^{(j)}}(\gamma)|^2e_\alpha
 =\tau_j^2e_\alpha.
\]
On the axes, \(H_0e_{(0,\ell)}=ae_{(0,t-\ell)}\) and
\(H_{m+1}e_{(\ell,0)}=ae_{(t-\ell,0)}\) for \(0\leq\ell\leq t\).
If \(\ell<t/2\), then \(t-\ell>t/2>dr^m\), which proves
\eqref{eq:blocks} also for \(j=0,m+1\).

Set \(U=\sum_{j=0}^{m+1}H_jP_j\) and \(E=H-U-U^*\).
By \eqref{eq:blocks},
\[
 U^2=0,\qquad
 U^*U=\sum_{j=0}^{m+1}\tau_j^2P_j=HU,
 \qquad EU=HU-U^2-U^*U=0.
\]
For \(x\in\ell^2(\N_0^2)\), write \(x'=x-x_0e_0\).
Since \(\sum_j\tau_j^2=\Lambda^2\) and
\(\tau_0=\tau_{m+1}=a\),
\[
 \Lambda^2\|x\|_2^2-\|Ux\|_2^2
 =\sum_{j=0}^{m+1}\tau_j^2\|(I-P_j)x\|_2^2
 \geq a^2\|x'\|_2^2,
\]
since every nonzero index lies outside \(L_0\) or \(L_{m+1}\).
Hence
\begin{equation}\label{eq:U}
 \|Ux\|_2^2\leq\Lambda^2\|x\|_2^2-a^2\|x'\|_2^2.
\end{equation}

Since \(P_jH_jP_j=0\), we have
\(H_j-H_jP_j-P_jH_j=Q_jH_jQ_j\).
As \(t\) is odd, the map \(\ell\mapsto t-\ell\) interchanges
the two halves of \(\{0,\ldots,t\}\). Thus
\(Q_0H_0Q_0=Q_{m+1}H_{m+1}Q_{m+1}=0\) and
\(E=\sum_{j=1}^m Q_jH_jQ_j\).
For \(1\leq j\leq m\), the condition
\(\alpha\in R_j\setminus L_j\)
requires \(\alpha_1\in[u_j/2,du_j]\) or
\(\alpha_2\in[v_j/2,dv_j]\).
The intervals in each family are pairwise disjoint, so each
\(\alpha\) belongs to at most two sets \(R_j\setminus L_j\).
Since \(Q_jx=Q_jx'\) and \(\|H_j\|\leq2/n\),
\[
 |(Ex,x)|\leq\frac2n\sum_{j=1}^m\|Q_jx'\|_2^2
 \leq\frac4n\|x'\|_2^2.
\]

Since \(U\) has finite rank, write \(f=x+y\) with
\(x\perp\ran U\) and \(y\in\ran U\).
Then \(U^*x=Uy=Ey=0\), so
\((Hf,f)=2\operatorname{Re}(Ux,y)+(Ex,x)\).
Using \eqref{eq:U}, \(a^2=8/n\) and \(\Lambda\leq2\), we obtain
\[
 \begin{aligned}
 |(Hf,f)|
 &\leq2\|Ux\|_2\|y\|_2+\frac4n\|x'\|_2^2\\
 &\leq\Lambda^{-1}\|Ux\|_2^2+\Lambda\|y\|_2^2
       +\frac4n\|x'\|_2^2\\
 &\leq\Lambda\|f\|_2^2+
       \left(\frac4n-\frac{a^2}{\Lambda}\right)\|x'\|_2^2
 \leq\Lambda\|f\|_2^2.
 \end{aligned}
\]
Since \(H\) is self-adjoint and \(\|He_0\|_2=\Lambda\),
we have \(\|\B_b\|=\|H\|=\Lambda\).
Taking \(r_n=b/\Lambda\) proves \eqref{prop:minimal:1}.

For \eqref{prop:minimal:2}, the polynomial
\((zw)^{s_n}r_n(z^{s_n+1},w^{s_n+1})\) has Fourier support
in \([s_n,\infty)^2\).
The Hankel norm is unchanged by
Lemma~\ref{lem:dilation}\,\eqref{lem:dilation:2} with
\(\alpha=(s_n+1,s_n+1)\) and \(\eta=(s_n,s_n)\).
Haar invariance gives the same \(L^1\) and \(L^2\) norms.
\end{proof}

\subsection{Iterated commutators of Hilbert transforms}\label{sec:applications}

For analytic symbols the iterated commutator reduces to a single
Hankel block (see the proof of Theorem~3.9 in~\cite{FS}). The polynomials of
Proposition~\ref{prop:minimal} then give a counterexample to
the lower bound of Ferguson and Lacey~\cite[Theorem~1.2]{FL}.

Let \(H_1\) and \(H_2\) denote the Hilbert transforms in the
first and second variables, respectively, defined by
\[
 \widehat{H_jf}(\xi)
 =-i\operatorname{sgn}(\xi_j)\widehat f(\xi),
 \qquad j=1,2.
\]
For \(\psi\in L^\infty(\R^2)\), let \(M_\psi f=\psi f\)
and define the iterated commutator on \(L^2(\R^2)\) by
\[
 C_\psi=[[M_\psi,H_1],H_2],
\]
where \([A,B]=AB-BA\).

The product Hardy space \(H^1_{\mathrm{prod}}(\R^2)\)
consists of all \(h\in L^1(\R^2)\) such that
\[
 H_1h,\ H_2h,\ H_1H_2h\in L^1(\R^2),
\]
and is equipped with the norm
\[
 \|h\|_{H^1_{\mathrm{prod}}(\R^2)}
 =\|h\|_1+\|H_1h\|_1+\|H_2h\|_1+\|H_1H_2h\|_1.
\]
We equip \(\mathrm{BMO}_{\mathrm{prod}}(\R^2)\) with the dual norm
\[
 \|\psi\|_{\mathrm{BMO}_{\mathrm{prod}}(\R^2)}
 =\sup_{\substack{h\in H^1_{\mathrm{prod}}(\R^2)\\
 \|h\|_{H^1_{\mathrm{prod}}(\R^2)}\leq1}}
 |(h,\psi)_{\R^2}|,
\]
where, for \(\psi\in L^\infty(\R^2)\),
\[
 (h,\psi)_{\R^2}
 =\int_{\R^2}h(x)\overline{\psi(x)}\,dx.
\]
For \(\varepsilon\in\{-1,1\}^2\) let \(\RP_\varepsilon\) denote
the quadrant projection
\[
 \widehat{\RP_\varepsilon f}(\xi)
  =\chi_{\Omega_\varepsilon}(\xi)\widehat f(\xi),\qquad
 \Omega_\varepsilon=\{\xi\in\R^2\mid \varepsilon_j\xi_j>0,\ j=1,2\}.
\]
We identify \(H^2(\C_+^2)\) with \(\RP_{++}L^2(\R^2)\), where
\(\C_+=\{z\in\C\mid\operatorname{Im}z>0\}\).

\begin{corollary}\label{cor:commutator}
For each analytic polynomial \(p\) on the bidisc there exists
\(\psi\in H^2(\C_+^2)\cap L^\infty(\R^2)\) such that
\begin{partslist}
\item\label{cor:commutator:1} \(\|\psi\|_{\mathrm{BMO}_{\mathrm{prod}}(\R^2)}\geq\tfrac14N(p)\).
\item\label{cor:commutator:2} \(\|C_\psi\|=4\|\B_p\|\).
\end{partslist}
Consequently, no constant \(C\) satisfies
\(\|\psi\|_{\mathrm{BMO}_{\mathrm{prod}}(\R^2)}
 \leq C\|C_\psi\|\) for all such \(\psi\).
\end{corollary}

\begin{proof}
Let \(\chi(t)=(t-i)/(t+i)\) and write
\(\chi(x)=(\chi(x_1),\chi(x_2))\). Define
\[
 Uu=a(u\circ\chi),\qquad Vf=a^2(f\circ\chi),\qquad
 a(x)=\frac1{\pi(x_1+i)(x_2+i)}.
\]
Then \(U:H^2(\T^2)\to H^2(\C_+^2)\) is unitary
\cite[Section~5]{LW}, and \(V(uv)=(Uu)(Uv)\).
Here \(\chi_*(|a|^2\,dx)=m\) and
\(a(x)^2/|a(x)|^2=\chi(x_1)\chi(x_2)\).
Taking \(P(z)=z_1z_2p(z)\), we obtain
\[
 \|Vf\|_1=\|f\|_1,\qquad
 (Vf,P\circ\chi)_{\R^2}=(f,p)_{\T^2}
 \qquad(f\in\mathcal P_2).
\]
The function \(P\circ\chi\) need not be square integrable.
For \(j=1,2\), the same substitution in the \(j\)-th variable gives
\[
 \int_{\R}(Vf)(x)\,dx_j=
 \frac{1}{\pi(x_{3-j}+i)^2}\int_\T z_j f(z)\,dm(z_j)=0,
 \qquad z_{3-j}=\chi(x_{3-j}).
\]
We may therefore replace \(P\circ\chi\) in the pairing by
\[
 \psi(x)=\bigl[P(z)-P(1,z_2)-P(z_1,1)+P(1,1)\bigr]_{z=\chi(x)}.
\]
Write the bracketed polynomial as \((1-z_1)(1-z_2)Q(z)\).
Since \(1-\chi(t)=2i/(t+i)\), we have
\(\psi=-4\pi UQ\in H^2(\C_+^2)\cap L^\infty(\R^2)\) and
\begin{equation}\label{eq:commutator-pairing}
 (Vf,\psi)_{\R^2}=(f,p)_{\T^2}.
\end{equation}

The Fourier support of \(Vf=(Uf)(U1)\) lies in the closed
positive quadrant. Thus \(H_jVf=-iVf\) for \(j=1,2\), and
\(\|Vf\|_{H^1_{\mathrm{prod}}(\R^2)}=4\|f\|_1\).
By \eqref{eq:commutator-pairing},
\(|(f,p)|\leq4\|f\|_1\|\psi\|_{\mathrm{BMO}_{\mathrm{prod}}(\R^2)}\).
Part~\eqref{cor:commutator:1} follows from
\eqref{eq:pre-N-duality}.

For \eqref{cor:commutator:2}, on the range of \(\RP_\delta\) the multiplier of \(H_j\)
is \(-i\delta_j\), so
\[
 \RP_\varepsilon C_\psi\RP_\delta
 =-(\varepsilon_1-\delta_1)(\varepsilon_2-\delta_2)
   \RP_\varepsilon M_\psi\RP_\delta .
\]
A nonzero block requires \(\varepsilon=-\delta\). As
\(\supp\widehat\psi\subseteq[0,\infty)^2\), multiplication
by \(\psi\) cannot move a positive frequency to a negative
one in either variable. Hence
\[
 C_\psi=-4\RP_{++}M_\psi\RP_{--}.
\]
The unit balls of \(\RP_{--}L^2\) and \(\RP_{++}L^2\)
consist of \(\overline{Uu}\) and \(Uv\) with
\(\|u\|_2,\|v\|_2\leq1\), respectively. Thus
\eqref{eq:commutator-pairing} and density imply
\[
 \tfrac14\|C_\psi\|
 =\sup_{\|u\|_2,\|v\|_2\leq1}|((Uu)(Uv),\psi)_{\R^2}|
 =\|\B_p\|.
\]
For \(p=r_n\) from Proposition~\ref{prop:minimal}, denote the resulting
symbol by \(\psi_n\). Then
\[
 \frac{\|\psi_n\|_{\mathrm{BMO}_{\mathrm{prod}}(\R^2)}}{\|C_{\psi_n}\|}
 \geq \frac{N(r_n)}{16\|\B_{r_n}\|}
 \geq\frac1{16\|r_n\|_1}\longrightarrow\infty .\qedhere
\]
\end{proof}

\begin{remark}
The norm identity and lower bound also hold for the real
symbol \(\psi+\overline\psi\). The two off-diagonal blocks \(C_\psi\) and
\(C_{\overline\psi}=C_\psi^*\) give
\(\|C_{\psi+\overline\psi}\|=\|C_\psi\|\), and
\eqref{eq:commutator-pairing} is unchanged since
\((Vf,\overline\psi)=0\).
\end{remark}

\section{Compact Hankel forms and continuous symbols}\label{sec:compact}

We now impose the additional requirement that the compact form have
a bounded symbol. To measure the obstruction to a continuous symbol,
we embed \(\ell^\infty/c_0\) isometrically into \(\K/\VMOA\).
We construct two contractions
\(T:\ell^\infty\to\K\) and \(S:\K\to\ell^\infty\)
such that
\[
 T(c_0)\subseteq\VMOA,\qquad S(\VMOA)\subseteq c_0,\qquad
 STc-c\in c_0\quad(c\in\ell^\infty),
\]
where \(c_0=\{c\in\ell^\infty\mid c_j\to0\}\).
The first two inclusions allow passage to the quotients, on
which the third condition makes the composition the identity.

\subsection{Localization on an arc}

We use disjoint arcs in the first variable to control the
norm of \(T\) and disjoint spectra to recover the coefficients
by \(S\). For \(\nu\in\N_+\), let \(\alpha=(\nu,\ldots,\nu)\).
By Lemma~\ref{lem:dilation}\,\eqref{lem:dilation:1} and the triangle inequality,
\[
 \|\B_{a(z_1)(q\circ\pi_\alpha)}\|\leq
 \left(\sum_{k=0}^{\nu-1}|a_k|\right)\|\B_q\|,\qquad
 a(z_1)=\sum_{k=0}^{\nu-1}a_kz_1^k .
\]

Multiplication by a cutoff may change all the Fourier
coefficients of a symbol. We first choose the symbol so that
its modulus is at most \(\delta\) wherever the cutoff differs
from one.

\begin{lemma}\label{lem:localization}
Let \(2\leq d<\infty\) and let \(J\subset\T\) be a nonempty
open arc. Fix an integer \(a_0\geq1\) and \(0<\delta<1/8\). There exist \(\Theta\in\mathcal T_d\) and
\(G\in\mathcal P_d\) such that, with \(C=P_+\Theta\),
\[
 \|\Theta\|_\infty\leq1,\qquad
 \sup_{z_1\notin J}|\Theta(z)|\leq\delta,\qquad
 \|\B_C\|<\delta ,
\]
\[
 \|G\|_1=1,\qquad 1-3\delta<(C,G)\leq1,\qquad
 \supp\widehat C\cup\supp\widehat G\subseteq
       \{\kappa\in\N_0^d\mid\kappa_1\geq a_0\}.
\]
\end{lemma}

\begin{proof}
Since \eqref{eq:intro-nehari-estimate} fails by
Theorem~\ref{thm:failure}\,\eqref{thm:failure:1} and
Proposition~\ref{prop:equivalence}, there exists
\(u\in\mathcal P_d\) with \(N(u)=1\) and
\(\|\B_u\|<\delta\). By \eqref{eq:pre-N-duality} we may
choose a symbol \(\Psi_0\) and a polynomial \(f\in\mathcal P_d\)
such that
\[
 P_+\Psi_0=u,\qquad \|\Psi_0\|_\infty=\|f\|_1=1,\qquad
 |(u,f)|>1-\delta .
\]
Let \(\Psi=\sigma_n^d\Psi_0\) and \(q=P_+\Psi=\sigma_n^d u\).
We have \((q,f)\to(u,f)\) and
\(\|\B_q\|\leq\|\B_u\|\) by
\eqref{eq:pre-fejer-operator}. For large \(n\), after a
change of phase of \(f\),
\[
 \|\Psi\|_\infty\leq1,\qquad \|\B_q\|<\delta,\qquad
 1-2\delta<(q,f)\leq1 .
\]

 For an integer \(r\geq2\)
let \(\ell=r^2\), \(\nu=4\ell\) and
\[
 a(w)=\frac{w^{2\ell}}r\sum_{h=0}^{r-1}w^h,\qquad
 g(w)=w^{2\ell}K_{\ell+1}(w).
\]
Both spectra lie in \([\ell,3\ell]\subset[0,\nu)\), and
\[
 \sum_k|\widehat a(k)|=1,\qquad |a(w)|\leq1,\qquad
 |a(w)|\leq\frac2{r|1-w|}\quad(w\ne1).
\]
Also \(\|g\|_1=\|K_{\ell+1}\|_1=1\), and by the Fourier expansion
of \(K_{\ell+1}\),
\[
 (a,g)=\frac1r\sum_{h=0}^{r-1}\left(1-\frac h{\ell+1}\right)
       =1-\frac{r-1}{2(\ell+1)} .
\]
Fix \(\xi\in J\) and choose \(r\) large enough that
\[
 \ell\geq a_0,\qquad \sup_{z_1\notin J}|a(\overline\xi z_1)|\leq\delta,
 \qquad (a,g)>1-\delta .
\]

With \(w=\overline\xi z_1\), define
\[
 \Theta(z)=a(w)\Psi(\pi_\alpha(z)),\qquad G(z)=g(w)f(\pi_\alpha(z)).
\]
The estimates on \(\Theta\) follow from those on \(a\)
and \(\Psi\). For \(k\in\Z\) and \(\ell\leq s\leq3\ell<\nu\),
\(\nu k+s\geq0\) precisely when \(k\geq0\). Consequently
\(C(z)=P_+\Theta(z)=a(w)q(\pi_\alpha(z))\), and every power of \(z_1\)
in \(C\) or \(G\) has exponent at least \(\ell\). By Lemma~\ref{lem:dilation}\,\eqref{lem:dilation:1},
\[
 \|\B_C\|\leq
 \Bigl(\sum_k|\widehat a(k)|\Bigr)\|\B_q\|<\delta .
\]

For \(R\in\mathcal T_1\) with spectrum in \((-\nu,\nu)\),
averaging \(R(\overline\xi z_1)\) over the \(\nu\)-th roots
of unity acting on \(z_1\) leaves only its constant term.
Since \(\pi_\alpha\) preserves Haar measure, for every
\(h\in L^1(\T^d)\) we have
\[
 \int_{\T^d}R(\overline\xi z_1)h(\pi_\alpha(z))\,dm(z)
 =\left(\int_\T R\,dm\right)\left(\int_{\T^d}h\,dm\right).
\]
The spectral condition holds for both \(R=|g|=K_{\ell+1}\) and
\(R=a\overline g\). Taking \(h=|f|\) and \(h=q\overline f\),
respectively, we obtain
\[
 \|G\|_1=\|g\|_1\|f\|_1=1,\qquad
 (C,G)=(a,g)(q,f)>(1-\delta)(1-2\delta)>1-3\delta .
\]
The upper bound follows from \(\|\Theta\|_\infty\leq1\).
\end{proof}

\subsection{The quotient by \texorpdfstring{\(\VMOA\)}{VMOA}}\label{sec:quotient}

\begin{proof}[Proof of Theorem~\ref{thm:quotient}]
Given \(\varepsilon>0\), take \(0<\delta_j<1/8\) with
\(2\sum_j\delta_j<\varepsilon\). Choose pairwise disjoint
open arcs \(I_j\subset\T\) and nonempty open arcs \(J_j\)
with \(\overline{J_j}\subset I_j\). Let \(\rho_j\in C(\T)\)
satisfy
\[
 0\leq\rho_j\leq1,\qquad \rho_j|_{J_j}=1,\qquad
 \supp\rho_j\subset I_j .
\]

We construct \(\Theta_j,C_j,G_j\) inductively.
For each \(j\geq1\), choose an integer \(a_j>j\) such that
\[
 \max\{\deg_{z_1}C_i,\deg_{z_1}G_i\}<a_j,
 \qquad 1\leq i<j.
\]
Apply Lemma~\ref{lem:localization} with \(J=J_j\), \(a_0=a_j\)
and \(\delta=\delta_j\) to obtain \(\Theta_j,G_j\), and set
\(C_j=P_+\Theta_j\). Then
\[
 (C_i,G_j)=0\quad(i\ne j),\qquad
 \|(1-\rho_j)\Theta_j\|_\infty\leq\delta_j .
\]

For \(c=(c_j)\in\ell^\infty\), define
\[
 \Phi_c(z)=\sum_{j\geq1}c_j\rho_j(z_1)\Theta_j(z),\qquad
 Tc=P_+\Phi_c .
\]
At most one summand is nonzero at any point. Hence the series
converges in \(L^2\) with \(N(Tc)\leq\|\Phi_c\|_\infty\leq
\|c\|_\infty\). For \(c\in c_0\) it converges uniformly,
so \(\Phi_c\) is continuous and \(Tc\in\VMOA\).

To use the spectral separation of the \(C_j\), we isolate the
error introduced by the cutoffs. Let
\[
 V_c=P_+\Bigl(\sum_{j\geq1}c_j(\rho_j-1)\Theta_j\Bigr).
\]
The series in parentheses converges uniformly by the bound
\(\|c_j(\rho_j-1)\Theta_j\|_\infty\leq\|c\|_\infty\delta_j\).
Thus \(V_c\in\VMOA\), \(N(V_c)\leq\|c\|_\infty\sum_j\delta_j\)
and
\begin{equation}\label{eq:quotient-symbol-decomposition}
 Tc=\sum_{j\geq1}c_jC_j+V_c \qquad\text{in }H^2 .
\end{equation}
The series \(\sum_j\overline{c_j}\B_{C_j}\) converges
in norm to a compact form, since the finite-rank terms have
norms at most \(\|c\|_\infty\delta_j\). On polynomials its
sum agrees with \(\B_{Tc}-\B_{V_c}\) by
\eqref{eq:quotient-symbol-decomposition}. The compactness of
\(\B_{V_c}\) now implies \(Tc\in\K\), with
\[
 \|\B_{Tc}\|
 \leq\sum_j|c_j|\|\B_{C_j}\|+N(V_c)
 \leq 2\|c\|_\infty\sum_j\delta_j .
\]

Define \(S:\K\to\ell^\infty\) by
\[
 Sb=\bigl((b,G_j)\bigr)_{j\geq1}.
\]
By \eqref{eq:pre-N-duality} and \(\|G_j\|_1=1\),
\(\|Sb\|_\infty\leq N(b)\). If \(v\in\mathcal P_d\), then
\((v,G_j)=0\) as soon as \(a_j\) exceeds the degree of \(v\) in
\(z_1\). Thus \(S(\VMOA)\subseteq c_0\) by density. In
particular \((V_c,G_j)\to0\). Pairing
\eqref{eq:quotient-symbol-decomposition} with \(G_j\) gives
\[
 (Tc,G_j)-c_j=c_j\bigl((C_j,G_j)-1\bigr)+(V_c,G_j)\longrightarrow0,
\]
since \((C_i,G_j)=0\) for \(i\ne j\) and
\(|(C_j,G_j)-1|<3\delta_j\).

The induced contractions \(\overline T[c]=[Tc]\) and
\(\overline S[b]=[Sb]\) satisfy \(\overline S\,\overline T=I\).
Consequently \(\overline T\) is an isometry, and the operator
\(Q=\overline T\,\overline S\) on \(\K/\VMOA\) satisfies
\[
 Q^2=Q,\qquad\|Q\|=1,\qquad
 \operatorname{ran}Q=\overline T(\ell^\infty/c_0).
\]
This proves \eqref{thm:quotient:1}. In particular,
\[
 \dist_N(Tc,\VMOA)=\|[c]\|_{\ell^\infty/c_0}
                  =\limsup_{j\to\infty}|c_j|.
\]
To prove \eqref{thm:quotient:2}, take \(c=(1,1,\ldots)\). The symbol \(b_1=Tc\) satisfies
\[
 1=\dist_N(b_1,\VMOA)\leq N(b_1)\leq1,\qquad
 \|\B_{b_1}\|\leq2\sum_j\delta_j<\varepsilon .
 \qedhere
\]
\end{proof}

\section{Schatten class estimates on finite polydiscs}\label{sec:schatten}

Let \(d=n+1\) with \(n\geq1\). For \(f,b\in\mathcal P_{n+1}\),
write \(f(z,w)\) and \(b(z,w)\), where
\(z=(z_1,\ldots,z_n)\) and \(w\) is the last variable.
For each \(z\in\D^n\), we construct a one-variable analytic
polynomial \(b_z\) from \(b\) such that
\((f,b)_{\T^{n+1}}\) can be recovered by integrating
\[
 (f(z,\cdot),b_z)_\T
 =\int_\T f(z,w)\overline{b_z(w)}\,dm(w)
\]
over \(\D^n\) with a suitable weight.
We then apply the one-variable Nehari theorem to \(\B_{b_z}\)
and estimate the integral of its Schatten norm in terms of
the Schatten norm of \(\B_b\).

\subsection{One-variable slices and their Schatten norms}

For \(w=x+iy\) in the unit disc \(\D\), let \(dA(w)=\pi^{-1}dx\,dy\) and
\(\tau(w)=1-|w|^2\). On \(\D^n\) write
\[
 \Delta(z)=\prod_{i=1}^n\tau(z_i),\qquad
 d\nu(z)=\prod_{i=1}^n\frac{dA(z_i)}{\tau(z_i)^2}.
\]

\begin{lemma}\label{lem:slices}
Let \(n\geq1\) and \(b\in\mathcal P_{n+1}\).
There are polynomials \(b_z\in\mathcal P_1\), \(z\in\D^n\), with the following properties.
\begin{partslist}
\item\label{lem:slices:1} For every \(f\in\mathcal P_{n+1}\),
\begin{equation}\label{eq:pairing-recovery}
 (f,b)_{\T^{n+1}}=
 3^n\int_{\D^n}\Delta(z)\bigl(f(z,\cdot),b_z\bigr)_\T\,d\nu(z).
\end{equation}
\item\label{lem:slices:2} For \(2\leq p<\infty\) these polynomials satisfy
\[
 \left(\int_{\D^n}\|\B_{b_z}\|_{\Sp}^p\,d\nu(z)\right)^{1/p}
 \leq 2^{n(1-1/p)}\|\B_b\|_{\Sp}.
\]
\end{partslist}
\end{lemma}

\begin{proof}
Let \(\mathcal H_n=\ell^2(\N_0^n)\), \(\mathcal H=\ell^2(\N_0)\)
and regard the Hankel matrix \(A=H_\beta\) of \(b\) as an
operator on \(\mathcal H_n\otimes\mathcal H\).
For \(z\in\D^n\) define \(X_z\in\mathcal H_n\) and
\(J_z:\mathcal H\to\mathcal H_n\otimes\mathcal H\) by
\[
 X_z(\kappa)=\prod_{i=1}^n
       \tau(z_i)^{3/2}(\kappa_i+1)\overline{z_i}^{\,\kappa_i},
 \qquad J_zu=X_z\otimes u .
\]
We identify functions in \(H^2\) with their coefficient
sequences. Since \(X_{\overline z}=\overline{X_z}\), the
bilinear form \((u,v)\mapsto\B_b(J_zu,J_zv)\) has matrix
\(D(z)=J_{\overline z}^{\,*}AJ_z\), with entries
\[
 D(z)_{k,\ell}=\sum_{\kappa,\lambda\in\N_0^n}
 X_z(\kappa)X_z(\lambda)\,\beta(\kappa+\lambda,k+\ell).
\]
These entries depend only on \(k+\ell\). Thus \(D(z)=H_{\beta_z}\), where
\[
 \beta_z(j)=D(z)_{0,j},\qquad
 b_z(w)=\sum_{j\geq0}\overline{\beta_z(j)}\,w^j .
\]

To prove \eqref{lem:slices:1}, take \(f(z,w)=z^\alpha w^j\).
The integrand is \(\Delta(z)z^\alpha\beta_z(j)\), so angular
integration retains only the terms with
\(\kappa+\lambda=\alpha\). For a coordinate with
\(\alpha_\ell=k\) the resulting factor is independent of
\(k\). Indeed, with \(t=|z_\ell|^2\) it is
\[
 \sum_{i=0}^k(i+1)(k-i+1)\int_0^1 t^k(1-t)^2\,dt
 =\binom{k+3}{3}\frac{2}{(k+1)(k+2)(k+3)}=\frac13.
\]
The integral is therefore \(3^{-n}\beta(\alpha,j)\). This
proves \eqref{eq:pairing-recovery} by linearity.

For \eqref{lem:slices:2} we use the estimates
\begin{equation}\label{eq:X-estimates}
 \begin{aligned}
  \|J_z\|^2&=\|X_z\|_2^2=\prod_{i=1}^n(1+|z_i|^2)\leq 2^n,\\
  \int_{\D^n}\|J_z^*v\|_2^2\,d\nu(z)&\leq\|v\|_2^2
          \qquad(v\in\mathcal H_n\otimes\mathcal H).
 \end{aligned}
\end{equation}
The first is immediate from
\(\sum_{k\geq0}(k+1)^2t^k=(1+t)/(1-t)^3\).
For the second, note that \(J_z^*v\) has coordinates
\((v_k,X_z)\) when \(v=\sum_k v_k\otimes e_k\). By angular
orthogonality, for \(u\in\mathcal H_n\),
\[
 \int_{\D^n}|(u,X_z)|^2\,d\nu(z)
   =\sum_{\kappa\in\N_0^n}|u(\kappa)|^2
      \prod_{i=1}^n\frac{\kappa_i+1}{\kappa_i+2}
   \leq\|u\|_2^2 .
\]
Applying this to each \(v_k\) and summing in \(k\) proves the
second inequality in \eqref{eq:X-estimates}.

For a unit vector \(u\in\mathcal H\) put \(v_{z,u}=J_z u/\|X_z\|_2\).
Using \(D(z)=J_{\bar z}^*AJ_z\) and Jensen's inequality for
\(t^{p/2}\) with respect to the spectral measure of \(|A|^2\)
at \(v_{z,u}\), we obtain
\[
 \begin{aligned}
 \|D(z)u\|_2^p
 &\leq\|X_z\|_2^p\|AJ_z u\|_2^p
 =\|X_z\|_2^{2p}(|A|^2v_{z,u},v_{z,u})^{p/2}\\
 &\leq\|X_z\|_2^{2p}(|A|^p v_{z,u},v_{z,u})\\
 &=\|X_z\|_2^{2p-2}(J_z^*|A|^pJ_z u,u)
 \leq 2^{n(p-1)}(J_z^*|A|^pJ_z u,u).
 \end{aligned}
\]
Summing over an orthonormal
eigenbasis of \(|D(z)|\), we obtain
\[
 \|D(z)\|_{\Sp}^p
 \leq2^{n(p-1)}\Tr(J_z^*|A|^pJ_z).
\]
Let \(w_j\) be orthonormal eigenvectors of \(|A|\) corresponding
to its nonzero eigenvalues \(s_j=s_j(A)\). The spectral
decomposition of \(|A|^p\) and the integral estimate in
\eqref{eq:X-estimates} give
\[
 \int_{\D^n}\Tr(J_z^*|A|^pJ_z)\,d\nu(z)
 =\sum_j s_j^p\int_{\D^n}\|J_z^*w_j\|_2^2\,d\nu(z)
 \leq\sum_j s_j^p=\|A\|_{\Sp}^p .
\]
Taking \(p\)-th roots proves the lemma.
\end{proof}

\subsection{Integration of the slice estimates}\label{sec:symbolproof}

\begin{proof}[Proof of Theorem~\ref{thm:schatten}]
For \(d=1\), parts \eqref{thm:schatten:1} and \eqref{thm:schatten:2} follow from Nehari~\cite{Nehari}
and Hartman~\cite{Hartman}, respectively. For \(0<p<2\) we have
\(\|A\|_{\mathcal S_2}\leq\|A\|_{\Sp}\), so it suffices to
treat \(d=n+1\), \(n\geq1\), and \(2\leq p<\infty\).
Let \(q=p/(p-1)\).

To prove \eqref{thm:schatten:1} for polynomials, take \(b,f\in\mathcal P_d\) and let \(b_z\) be as in
Lemma~\ref{lem:slices}\,\eqref{lem:slices:1}. Write \(F(z)=\|f(z,\cdot)\|_{L^1(\T)}\).
By Nehari's theorem in the last variable,
\[
 \bigl|\bigl(f(z,\cdot),b_z\bigr)_{\T}\bigr|
 \leq F(z)\|\B_{b_z}\|
 \leq F(z)\|\B_{b_z}\|_{\Sp}.
\]
Applying H\"older's inequality in \eqref{eq:pairing-recovery}
and then Lemma~\ref{lem:slices}\,\eqref{lem:slices:2}, we obtain
\[
 \begin{aligned}
 |(f,b)|&\leq 3^n\|\Delta F\|_{L^q(\nu)}
      \left(\int_{\D^n}\|\B_{b_z}\|_{\Sp}^p\,d\nu(z)\right)^{1/p}\\
 &\leq \bigl(3\cdot2^{1-1/p}\bigr)^n\|\Delta F\|_{L^q(\nu)}
                          \|\B_b\|_{\Sp}.
 \end{aligned}
\]

To estimate \(\|\Delta F\|_{L^q(\nu)}\), we use
Kulikov's inequality~\cite[Corollary~1.3]{Kulikov}
\[
 (q-1)\int_\D |h(w)|^q\tau(w)^{q-2}\,dA(w)
 \leq\|h\|_{L^1(\T)}^q,\qquad h\in\mathcal P_1 .
\]
Write \(d\mu_q(w)=\tau(w)^{q-2}dA(w)\), so that
\(\Delta^q\,d\nu=d\mu_q^{\otimes n}\). Applying the embedding in
the last coordinate and then Minkowski's inequality gives
\[
 \|h\|_{L^q(\mu_q^{\otimes j})}\leq
 (q-1)^{-1/q}\int_\T
 \|h(\cdot,\zeta)\|_{L^q(\mu_q^{\otimes(j-1)})}\,dm(\zeta),
 \qquad 2\leq j\leq n .
\]
Iteration yields
\[
 \|\Delta h\|_{L^q(\nu)}
 \leq(q-1)^{-n/q}\|h\|_{L^1(\T^n)}
 \leq p^n\|h\|_{L^1(\T^n)},\qquad h\in\mathcal P_n,
\]
where we used \(q-1=1/(p-1)\). By Minkowski's inequality
in the last variable,
\[
 \|\Delta F\|_{L^q(\nu)}
 \leq\int_\T\|\Delta f(\cdot,\zeta)\|_{L^q(\nu)}\,dm(\zeta)
 \leq p^n\|f\|_1 .
\]
Since \(3\cdot2^{1-1/p}\leq6\), taking the supremum over
\(\|f\|_1\leq1\) in \eqref{eq:pre-N-duality} yields
\[
 N(b)\leq (6p)^{d-1}\|\B_b\|_{\Sp}.
\]

For a general \(\B_b\in\Sp\), \eqref{eq:means-N} and \eqref{eq:means-convergence} give
\[
 N(b)=\lim_{k\to\infty}N(\sigma_k^d b)
 \leq(6p)^{d-1}\lim_{k\to\infty}\|\B_{\sigma_k^d b}\|_{\Sp}
 =(6p)^{d-1}\|\B_b\|_{\Sp}.
\]
This proves \eqref{thm:schatten:1} for \(p\geq2\) and hence for all \(p>0\) by the reduction above.

For \eqref{thm:schatten:2}, take \(r=\max\{2,p\}\). By
\eqref{thm:schatten:1} and \eqref{eq:means-convergence},
\[
 N(b-\sigma_k^d b)\leq (6r)^{d-1}
  \|\B_b-\B_{\sigma_k^d b}\|_{\mathcal S_r}\longrightarrow0 .
\]
Hence \(b\in\VMOA(\T^d)\).
\end{proof}

\begin{corollary}\label{cor:rank}
Let \(1\leq d<\infty\).
\begin{partslist}
\item\label{cor:rank:1} For \(d\geq2\), neither \(\B_{b_0}\) nor \(\B_{b_1}\) belongs to
\(\Sp\) for any \(0<p<\infty\).
\item\label{cor:rank:2} If \(\B_b\) has finite rank \(R\geq1\), then
\[
 N(b)\leq C'_d(1+\log R)^{d-1}\|\B_b\|.
\]
\end{partslist}
\end{corollary}

\begin{proof}
Part \eqref{cor:rank:1} follows from Theorem~\ref{thm:schatten}\,\eqref{thm:schatten:2}
since \(b_0\notin\BMOA\) and \(b_1\notin\VMOA\).
For \eqref{cor:rank:2}, take \(p=\max\{2,\log R\}\)
in Theorem~\ref{thm:schatten}\,\eqref{thm:schatten:1} and use
\[
 \|\B_b\|_{\Sp}\leq R^{1/p}\|\B_b\|
 \leq e\|\B_b\|. \qedhere
\]
\end{proof}

For the polynomials \(r_n\) of Proposition~\ref{prop:minimal},
\(\|\B_{r_n}\|=1\) and \(N(r_n)\geq\|r_n\|_1^{-1}\geq c\sqrt n\).
Thus Theorem~\ref{thm:schatten}\,\eqref{thm:schatten:1} gives
\(\|\B_{r_n}\|_{\Sp}\to\infty\) for each fixed \(0<p<\infty\),
and the rank estimate gives
\(\operatorname{rank}\B_{r_n}\geq\exp(c'\sqrt n)\) for large \(n\).

\section{The fourth Schatten class and Helson forms}\label{sec:four}

We first reduce Theorem~\ref{thm:helson}\,\eqref{thm:helson:1}
to a dimension-independent estimate for analytic polynomials.

\subsection{Finite sections of Helson matrices}\label{sec:finite}

For \(1\leq p<\infty\), \(H^p(\T^\infty)\) is the closure in \(L^p(\T^\infty)\)
of the analytic polynomials in finitely many variables. Recall the
prime factorization map \(n\mapsto\alpha(n)\) from the introduction.
Let \(b\in H^2(\T^\infty)\). Its Helson matrix \(M_a=(a_{mn})_{m,n\geq1}\)
is generated by the complex conjugates of the Fourier coefficients of \(b\),
\[
 a_n=\overline{\widehat b(\alpha(n))},\qquad
 b(z)=\sum_{n\geq1}\overline{a_n}z^{\alpha(n)}.
\]
Set \(\mathcal I_d=\{n\in\N_+\mid\alpha_j(n)=0\text{ for }j>d\}\).
For \(n\in\mathcal I_d\), we regard \(\alpha(n)\) as an element of \(\N_0^d\)
by retaining its first \(d\) coordinates. Then
\[
 b^{[d]}(z):=\int_{\T^\infty}b(z,w)\,dm(w)
 =\sum_{n\in\mathcal I_d}\overline{a_n}z^{\alpha(n)},\qquad z\in\T^d.
\]
Since \((h,b)=(h,b^{[d]})\) for \(h\in\mathcal P_d\),
Hahn--Banach and \eqref{eq:pre-N-duality} give
\[
 N(b)=\sup_{d\geq1}\ \sup_{\substack{h\in\mathcal P_d\\\|h\|_1\leq1}}
 |(h,b^{[d]})|=\sup_{d\geq1}N(b^{[d]}).
\]
Define the isometry
\[
 J_d:\ell^2(\N_0^d)\longrightarrow\ell^2(\N_+),\qquad
 J_d e_{\alpha(n)}=e_n\quad(n\in\mathcal I_d).
\]
For \(m,n\in\mathcal I_d\), the identity
\(\alpha(mn)=\alpha(m)+\alpha(n)\) gives
\[
 (J_d^*M_aJ_d)_{\alpha(m),\alpha(n)}
 =a_{mn}=\overline{\widehat{b^{[d]}}(\alpha(m)+\alpha(n))}
 =H(b^{[d]})_{\alpha(m),\alpha(n)}.
\]
In particular, \(\|\B_{b^{[d]}}\|_{\Sp}\leq\|M_a\|_{\Sp}\) for
\(0<p<\infty\) by the ideal property.
Viewed on \(\T^\infty\), \(b^{[d]}\) has Helson matrix
\(E_dM_aE_d\), where \(E_d=J_dJ_d^*\). Since \(E_d\) increases
strongly to the identity, finite-rank approximation gives
\[
 \|M_a-E_dM_aE_d\|_{\mathcal S_4}\longrightarrow0
 \qquad(M_a\in\mathcal S_4).
\]
In each finite dimension, Fej\'er means converge in the same
Schatten norm by \eqref{eq:means-convergence}. Adjoining unused
variables preserves this norm by Subsection~\ref{sec:adjoin}.
Hence in both finite and infinite dimension, if \(\B_b\in\mathcal S_4\),
there are analytic polynomials \(q_n\) in finitely many variables with
\[
 \|\B_{q_n}-\B_b\|_{\mathcal S_4}\longrightarrow0 .
\]

It therefore suffices to prove
\begin{equation}\label{eq:finite}
 |(h,b)|\leq\|h\|_1\|\B_b\|_{\mathcal S_4},
 \qquad h,b\in\mathcal P_d,\quad 1\leq d<\infty .
\end{equation}
Indeed, \eqref{eq:pre-N-duality} and the formula for \(N(b)\) above
give \(N(q_n-q_m)\leq\|\B_{q_n}-\B_{q_m}\|_{\mathcal S_4}\).
As in Subsection~\ref{sec:bmo}, \(P_+C(\T^d)\) is complete in the
norm \(N\) even for \(d=\infty\). Rudin's theorem~\cite[Theorem~3.3]{Rudin}
applies since \(\T^\infty\) is a compact group and the kernel of
\(P_+\) in \(L^\infty\) is weak-* closed and translation invariant.
Thus \(q_n\) converges in \(N\) to an element of \(P_+C(\T^d)\).
This limit is \(b\), since \(\|\cdot\|_2\leq N(\cdot)\) and the first
columns give \(\|q_n-b\|_2\leq\|\B_{q_n}-\B_b\|_{\mathcal S_4}\).
Consequently, for \(0<p\leq4\),
\[
 N(b)=\lim_n N(q_n)\leq\lim_n\|\B_{q_n}\|_{\mathcal S_4}
     =\|\B_b\|_{\mathcal S_4}\leq\|\B_b\|_{\Sp}.
\]

\subsection{A fourth moment identity for backward shifts}

For \(\gamma\in\N_0^d\) define
\[
 B^\gamma b(z)=\sum_{\alpha\in\N_0^d}
                \widehat b(\alpha+\gamma)z^\alpha .
\]
\begin{lemma}\label{lem:trace}
For every \(d\ge1\) and every analytic polynomial \(b\) on \(\T^d\),
\begin{equation}\label{eq:trace}
 \norm{\B_b}_{\mathcal S_4}^4=\sum_{\gamma\in\N_0^d}
                       \int_{\T^d}|B^\gamma b|^4\dm .
\end{equation}
\end{lemma}
\begin{proof}
Write \(b_\alpha=\widehat b(\alpha)\). The matrix
\(A=(b_{\kappa+\lambda})_{\kappa,\lambda\in\N_0^d}\) is the
entrywise conjugate of \(H_\beta\) and has the same singular
values. Expanding the trace gives
\[
 \|\B_b\|_{\mathcal S_4}^4=\Tr((AA^*)^2)
 =\sum_{r,s,u,v\in\N_0^d} b_{r+u}b_{s+v}\overline{b_{r+v}b_{s+u}} .
\]
Since addition of multi-indices is coordinatewise, it suffices
to consider one coordinate. For fixed \(i,j,k,l\in\N_0\),
the term \(b_i b_j\overline{b_k b_l}\) occurs in the trace
expansion once for each quadruple \((r,s,u,v)\in\N_0^4\)
satisfying
\[
 r+u=i,\qquad s+v=j,\qquad r+v=k,\qquad s+u=l.
\]
There are no solutions unless \(i+j=k+l\). In that case the admissible
values of \(r\) are exactly those satisfying
\[
 \max(0,i-l)\leq r\leq\min(i,k),\quad
 u=i-r,\quad v=k-r,\quad s=l-i+r.
\]
There are \(1+\min(i,j,k,l)\) such values. On the right of
\eqref{eq:trace}, the integral
imposes the same balance condition, and the shift can be any integer
from \(0\) to \(\min(i,j,k,l)\). The counts multiply over the coordinates.
\end{proof}

In one variable, \(B=S^*\) is the backward shift on \(H^2(\T)\),
where \(S\) denotes multiplication by \(\zeta\).
For \(d=1\), identity \eqref{eq:trace} extends to every
scalar-valued function \(g\) holomorphic in a neighborhood
of \(\overline{\D}\).

Let \(g_{\leq n}(\zeta)=\sum_{j=0}^n g_j\zeta^j\) be the
\(n\)-th Taylor polynomial of \(g\).
Since the Taylor coefficients of \(g\) decay exponentially,
\[
 \norm{\B_g-\B_{g_{\leq n}}}_{\mathcal S_4}^2
 \leq\norm{\B_g-\B_{g_{\leq n}}}_{\mathcal S_2}^2
 =\sum_{j>n}(j+1)|g_j|^2\longrightarrow0.
\]
Moreover, since
\[
 B^k\zeta^j=
 \begin{cases}
 \zeta^{j-k},&0\leq k\leq j,\\
 0,&k>j,
 \end{cases}
\]
the triangle inequality in \(\ell^4(L^4(\T))\) gives
\[
 \begin{aligned}
 \left(\sum_{k\geq0}
 \|B^k(g-g_{\leq n})\|_4^4\right)^{1/4}
 &\leq\sum_{j>n}|g_j|
 \left(\sum_{k=0}^j\|\zeta^{j-k}\|_4^4\right)^{1/4}\\
 &=\sum_{j>n}(j+1)^{1/4}|g_j|
 \longrightarrow0.
 \end{aligned}
\]
Applying \eqref{eq:trace} to \(g_{\leq n}\) and passing
to the limit yields
\[
 \|\B_g\|_{\mathcal S_4}^4
 =\sum_{k\geq0}\int_\T|B^kg|^4\dm.
\]

\subsection{The vector-valued pairing and its optimal constant}

To separate one variable in \eqref{eq:finite}, we need to control
a vector-valued pairing by a sum of fourth moments. The coefficient
space will encode the shifts in the remaining variables.
Let \(Y\ne\{0\}\) be a finite-dimensional complex subspace of
\(L^4(\Omega,\mu)\), where \(\mu\) is \(\sigma\)-finite. Let \(X\) be the
space of continuous conjugate-linear functionals on \(Y\), with its
operator norm and the pairing \(\ip{x}{y}=x(y)\). Thus the pairing is
linear in \(x\) and conjugate-linear in \(y\). For analytic polynomials
\(f\) and \(G\) with values in \(X\) and \(Y\), respectively, put
\[
 [f,G]=\int_\T\ip{f(\zeta)}{G(\zeta)}\dm(\zeta),\qquad
 \norm f_1=\int_\T\norm f_X\dm,\qquad
 \E(G)=\sum_{k\geq0}\int_\T\norm{B^kG}_Y^4\dm .
\]

Fix \(Y\) and let \(C\) be the supremum of
\(|[f,G]|/(\norm f_1\E(G)^{1/4})\) over nonzero polynomial pairs.
Constant functions give \(C\geq1\). To see that \(C<\infty\),
choose a basis \(y_1,\ldots,y_q\) of \(Y\) with coordinate
functionals \(\ell_j\). Set \(h_j=\ip f{y_j}\) and
\(g_j=\ell_j(G)\). Since \(\ell_j\) commutes with \(B\),
Nehari's theorem and Lemma~\ref{lem:trace} give
\[
 \|\B_{g_j}\|_{\mathcal S_4}^4=\sum_{k\geq0}\|\ell_j(B^kG)\|_4^4
 \leq \|\ell_j\|^4\E(G).
\]
Using \(\|h_j\|_1\leq\|y_j\|_Y\|f\|_1\), we obtain
\[
 \begin{aligned}
 |[f,G]|&\leq\sum_j |(h_j,g_j)|
 \leq\sum_j\|h_j\|_1\|\B_{g_j}\|_{\mathcal S_4}\\
 &\leq\left(\sum_j\|y_j\|_Y\|\ell_j\|\right)\|f\|_1\E(G)^{1/4}.
 \end{aligned}
\]

We may now use functions holomorphic on a neighborhood of the closed
disc. Indeed, \(\E^{1/4}\) is a norm by its definition as an
\(\ell^4(L^4(\T;Y))\) norm, and
\(\E(\zeta^j v)^{1/4}=(j+1)^{1/4}\norm v_Y\).
If \(G_{\leq n}\) is the \(n\)-th Taylor polynomial, then
\[
 \E(G-G_{\leq n})^{1/4}
 \leq\sum_{j>n}(j+1)^{1/4}\|\widehat G(j)\|_Y\longrightarrow0.
\]
The Taylor polynomials of both functions also converge uniformly.
Hence the same constant \(C\) applies.

Choose measurable representatives of the basis vectors. For almost
every \(\omega\), \(G_\omega=\sum_j y_j(\omega)g_j\) is a scalar
function holomorphic past the unit circle. By Tonelli's theorem and
the extension of \eqref{eq:trace} by Taylor approximation,
\begin{equation}\label{eq:fubini}
        \E(G)=\int_\Omega\norm{\B_{G_\omega}}_{\mathcal S_4}^4\ddmu(\omega).
\end{equation}

Separating the zeroth shift gives
\begin{equation}\label{eq:split}
 \E(G)=\int_\T\norm G_Y^4\dm+\E(BG),\qquad
 \E(\zeta G)=\int_\T\norm G_Y^4\dm+\E(G)\leq2\E(G).
\end{equation}

\subsection{Centering by disc automorphisms}\label{sec:centering}

We use the second term in \eqref{eq:split} to normalize \(f\) so
that the first Fourier coefficient of \(\|f\|_X\) vanishes. The
normalization must preserve both norms and the pairing.

\Needspace{5\baselineskip}
\begin{lemma}\label{lem:invariant}
Let \(G\) be a \(Y\)-valued function holomorphic in a neighborhood
of \(\overline{\D}\). For every automorphism \(\varphi\) of \(\D\),
\[
 \E\bigl(B(G\circ\varphi)\bigr)=\E(BG).
\]
\end{lemma}

\begin{proof}
Let \(g\) be a scalar-valued function holomorphic in a neighborhood
of \(\overline{\D}\), and let \(M_g\) denote multiplication by \(g\)
on \(L^2(\T)\). For \(i,j\geq0\),
\[
 \bigl(P_+M_g\zeta^{-j-1},\zeta^i\bigr)
 =\widehat g(i+j+1)=\widehat{Bg}(i+j).
\]
Thus, with respect to the orthonormal bases
\((\zeta^{-j-1})_{j\geq0}\) of \(H^2(\T)^\perp\) and
\((\zeta^i)_{i\geq0}\) of \(H^2(\T)\), the matrix of
\(P_+M_g|_{H^2(\T)^\perp}\) is the entrywise conjugate of
the Hankel matrix of \(\B_{Bg}\). Consequently,
\[
 \|\B_{Bg}\|_{\mathcal S_4}
 =\|P_+M_g(I-P_+)\|_{\mathcal S_4}.
\]

Choose a holomorphic square root of \(\varphi'\) in a neighborhood
of \(\overline{\D}\) and define
\[
 U_\varphi u=\sqrt{\varphi'}\,(u\circ\varphi),
 \qquad u\in L^2(\T).
\]
A change of variables on \(\T\) gives
\[
 \|U_\varphi u\|_2^2
 =\int_\T|\varphi'(\zeta)|\,|u(\varphi(\zeta))|^2\dm(\zeta)
 =\|u\|_2^2.
\]
The inverse is given by
\(U_\varphi^{-1}u=(u/\sqrt{\varphi'})\circ\varphi^{-1}\).
Thus \(U_\varphi\) is unitary. Since both \(U_\varphi\) and
\(U_\varphi^{-1}\) map analytic polynomials into \(H^2(\T)\),
density gives \(U_\varphi H^2(\T)=H^2(\T)\).
Hence \(U_\varphi P_+=P_+U_\varphi\).
Using \(U_\varphi M_g=M_{g\circ\varphi}U_\varphi\), we obtain
\[
 P_+M_{g\circ\varphi}(I-P_+)
 =U_\varphi P_+M_g(I-P_+)U_\varphi^{-1}.
\]
Unitary invariance of the Schatten norm therefore gives
\[
 \|\B_{B(g\circ\varphi)}\|_{\mathcal S_4}
 =\|\B_{Bg}\|_{\mathcal S_4}.
\]

Applying this identity to \(g=G_\omega\) for almost every
\(\omega\in\Omega\) and using \eqref{eq:fubini}, we conclude that
\[
 \E\bigl(B(G\circ\varphi)\bigr)
 =\int_\Omega\|\B_{B(G_\omega\circ\varphi)}\|_{\mathcal S_4}^4
 \ddmu(\omega)
 =\int_\Omega\|\B_{BG_\omega}\|_{\mathcal S_4}^4\ddmu(\omega)
 =\E(BG). \qedhere
\]
\end{proof}

For \(a\in\D\), set
\[
 \varphi_a(\zeta)=\frac{a+\zeta}{1+\bar a\zeta},\qquad
 \psi_a(\zeta)=\varphi_a^{-1}(\zeta)=\frac{\zeta-a}{1-\bar a\zeta}.
\]

\begin{lemma}\label{lem:center}
Let \(f\) and \(G\) be holomorphic in a neighborhood of
\(\overline{\D}\) with values in \(X\) and \(Y\), respectively.
Suppose that \(\|f\|_1=\E(G)=1\).
There exists \(a\in\D\) such that the functions
\[
 \widetilde f=\varphi_a'(f\circ\varphi_a),\qquad
 \widetilde G=B\bigl((\zeta G)\circ\varphi_a\bigr)
\]
satisfy
\[
 \|\widetilde f\|_1=\E(\widetilde G)=1,\qquad
 [\widetilde f,\widetilde G]=[f,G],
\]
and
\begin{equation}\label{eq:center}
 \int_\T\bar\zeta\,\|\widetilde f(\zeta)\|_X\dm(\zeta)=0.
\end{equation}
\end{lemma}

\begin{proof}
For any \(a\in\D\), the change of variables \(t=\varphi_a(\zeta)\)
gives
\[
 \|\widetilde f\|_1
 =\int_\T|\varphi_a'(\zeta)|\,\|f(\varphi_a(\zeta))\|_X\dm(\zeta)
 =\|f\|_1=1.
\]
Applying Lemma~\ref{lem:invariant} to \(\zeta G\), we obtain
\[
 \E(\widetilde G)
 =\E\bigl(B((\zeta G)\circ\varphi_a)\bigr)
 =\E\bigl(B(\zeta G)\bigr)=\E(G)=1.
\]

For \(\zeta\in\T\), the definition of the backward shift gives
\[
 \widetilde G(\zeta)
 =\frac{\varphi_a(\zeta)G(\varphi_a(\zeta))-aG(a)}{\zeta}.
\]
The term involving \(aG(a)\) vanishes in the pairing since
\(\int_\T\zeta\widetilde f(\zeta)\dm(\zeta)=0\).
Moreover, on \(\T\),
\[
 \zeta\varphi_a'(\zeta)\overline{\varphi_a(\zeta)}
 =\frac{1-|a|^2}{|1+\bar a\zeta|^2}
 =|\varphi_a'(\zeta)|.
\]
By conjugate linearity in the second variable,
\[
 \begin{aligned}
 {}[\widetilde f,\widetilde G]
 &=\int_\T|\varphi_a'(\zeta)|
 \ip{f(\varphi_a(\zeta))}{G(\varphi_a(\zeta))}\dm(\zeta)\\
 &=\int_\T\ip{f(t)}{G(t)}\dm(t)=[f,G].
 \end{aligned}
\]

It remains to choose \(a\) so that \eqref{eq:center} holds.
Since \(\psi_a=\varphi_a^{-1}\), the same change of variables gives
\[
 \int_\T\zeta\,\|\widetilde f(\zeta)\|_X\dm(\zeta)
 =\int_\T\psi_a(t)\|f(t)\|_X\dm(t)=:F(a).
\]
For \(\xi\in\T\) and \(t\in\T\setminus\{\xi\}\),
\[
 \lim_{a\to\xi}\psi_a(t)
 =\frac{t-\xi}{1-\bar\xi t}=-\xi.
\]
Since \(|\psi_a(t)|=1\) on \(\T\) and \(\|f\|_1=1\),
the dominated convergence theorem gives a continuous extension
of \(F\) to \(\overline{\D}\) with \(F(\xi)=-\xi\).
If \(F\) had no zero in \(\D\), the curves
\(\xi\mapsto F(r\xi)\), \(0\leq r\leq1\), would contract
the curve \(\xi\mapsto-\xi\) to a point in \(\C\setminus\{0\}\).
This is impossible since the curve has winding number \(1\)
about the origin.
Thus \(F(a)=0\) for some \(a\in\D\).
Taking complex conjugates gives \eqref{eq:center}.
\end{proof}

\subsection{Averaged perturbations and the sharp constant}\label{sec:average}

For a normalized pair satisfying \eqref{eq:center}, compose both functions
with the same automorphism without introducing weights.
For the Poisson kernel \(P_z(\zeta)=(1-|z|^2)/|1-\bar z\zeta|^2\), write
\(\PP_z u=\int_\T P_z(\zeta)u(\zeta)\dm(\zeta)\), \(z\in\D\).
For \(s\in\C\) set \(G_s(\zeta)=(1+s\zeta)G(\zeta)\) and write
\begin{equation}\label{eq:families}
 \begin{aligned}
 A(z)&=\PP_z\norm f_X,\\
 R(z,s)&=\E(BG_s)+\PP_z\norm{G_s}_Y^4,\\
 J(z,s)&=\PP_z\ip f{G_s}.
 \end{aligned}
\end{equation}
Since \(\abs{\psi_z'(\zeta)}=P_z(\zeta)\) on \(\T\), change of variables gives
\[
 \norm{f\circ\varphi_z}_1=A(z),\qquad
 [f\circ\varphi_z,G_s\circ\varphi_z]=J(z,s).
\]
By \eqref{eq:split} and Lemma~\ref{lem:invariant},
\(\E(G_s\circ\varphi_z)=R(z,s)\). Thus
\begin{equation}\label{eq:major}
                 |J(z,s)|\leq C A(z)R(z,s)^{1/4}.
\end{equation}
For each fixed \(s\), the three functions in \eqref{eq:families} are
harmonic in \(z\).

Multiplying \(f\) by a constant of modulus one, we may suppose
\(L=|[f,G]|=[f,G]\). Put
\[
       \beta=\int_\T\norm G_Y^4\dm=1-\E(BG).
\]
The following estimate measures the cost of the nonconstant part of
\(G\) in terms of the deficit \(1-L/C\).

\begin{proposition}\label{prop:average}
For \(0<r\leq1/2\), every normalized centered pair satisfies
\begin{equation}\label{eq:deficit}
          r^3\E(BG)\le(1+r^3)(1-L/C)+4r^4 .
\end{equation}
\end{proposition}
\begin{proof}
Let \(\eta\) vary on \(\T\) with normalized Haar measure, write \(\av\)
for this average, and choose
\[
                     z=r\eta,\qquad s=r^2\bar\eta .
\]
The first Fourier mode of the Poisson kernel has size \(r\), so its
product with the perturbation has size \(r^3\). The terms quadratic
in the perturbation are of order \(r^4\). We evaluate the terms separately.

For \(j\in\Z\), the Fourier expansion of the Poisson kernel gives
\[
 P_{r\eta}(\zeta)=\sum_{k\in\Z}r^{|k|}\bar\eta^k\zeta^k,\qquad
  \av[\eta^j P_{r\eta}(\zeta)]=r^{|j|}\zeta^j .
\]
Using this with \(j=0,1\) and
\(\ip f{G_s}=(1+r^2\eta\bar\zeta)\ip{f}{G}\), we obtain
\begin{equation}\label{eq:meanJ}
 \av J=\int_\T(1+r^2\bar\zeta\,r\zeta)\ip{f(\zeta)}{G(\zeta)}\dm(\zeta)
       =(1+r^3)L .
\end{equation}
With \(\rho=\norm f_X\), we have \(\widehat\rho(0)=1\) and
\(\widehat\rho(\pm1)=0\) by \eqref{eq:center}. Because
\(|\widehat\rho(j)|\leq1\), Parseval gives
\[
 \av A=1,\qquad
 \av A^2=1+2\sum_{j\ge2}r^{2j}|\widehat\rho(j)|^2
       \leq 1+\frac{2r^4}{1-r^2}.
\]
For \(R\), first use \(BG_s=BG+sG\). Let
\(u_k(\zeta,\omega)=(B^kG)_\omega(\zeta)\) and set
\[
 T=\sum_{k\geq0}\int_{\T\times\Omega}|u_{k+1}|^2|u_k|^2\dm\,d\mu
    \leq \E(BG)^{1/2}\E(G)^{1/2}\leq1.
\]
For scalars \(u,v\), Parseval's identity applied to
\((u+r^2\bar\eta v)^2\) gives
\[
 \av|u+r^2\bar\eta v|^4=|u|^4+4r^4|u|^2|v|^2+r^8|v|^4.
\]
Applying this inside the integrals defining \(\E\), we obtain
\[
                  \av\E(BG_s)=1-\beta+4r^4 T+r^8 .
\]
For the boundary term, expand
\((1+r^2\bar\eta\zeta)^2(1+r^2\eta\bar\zeta)^2\). With \(\zeta\) fixed,
the Poisson identity used in \eqref{eq:meanJ} gives
\[
 \begin{aligned}
 \av\!\left[P_{r\eta}(\zeta)|1+r^2\bar\eta\zeta|^4\right]
 &=\sum_{i,j=0}^2\binom{2}{i}\binom{2}{j}r^{2(i+j)+|i-j|}\\
 &=1+4r^3+4r^4+2r^6+4r^7+r^8 .
 \end{aligned}
\]
Consequently,
\begin{equation}\label{eq:meanR}
 \begin{aligned}
 \av R
 &=1+4r^3 \beta+4r^4(T+\beta)+2r^6 \beta+4r^7 \beta+r^8(1+\beta)\\
 &\leq 1+4r^3 \beta+10r^4 .
 \end{aligned}
\end{equation}
The last bound uses \(T,\beta\leq1\) and
\(8+2r^2+4r^3+2r^4<10\). By the arithmetic--geometric mean
inequality applied to \(A,A,A^2,R\),
\[
     4C^{-1}\RR J\leq 4 A R^{1/4}\leq 2A+A^2+R .
\]
Taking averages and using \eqref{eq:meanJ}--\eqref{eq:meanR}, we obtain
\[
 (1+r^3)L/C\leq1+r^3\beta
       +\tfrac14\left(10+\frac{2}{1-r^2}\right)r^4
 \leq1+r^3\beta+4r^4 .
\]
Rearranging proves \eqref{eq:deficit}.
\end{proof}

We now apply Proposition~\ref{prop:average} to a maximizing sequence.
The nonconstant part of \(G\) tends to zero in the norm \(\E^{1/4}\),
which reduces the determination of \(C\) to constant functions.

\begin{theorem}\label{th:vector}
Let \(Y\) be a nonzero finite-dimensional subspace of \(L^4(\Omega,\mu)\)
and \(X\) its conjugate dual. For analytic polynomials \(f,G\) with
values in \(X,Y\), respectively,
\[
 |[f,G]|\leq\|f\|_1\,\E(G)^{1/4}.
\]
\end{theorem}
\begin{proof}
By Lemma~\ref{lem:center}, we may take normalized centered pairs \((f_n,G_n)\) with
\(L_n=[f_n,G_n]\to C\), \(L_n\geq0\). For every fixed \(0<r\leq1/2\),
\eqref{eq:deficit} gives \(\limsup_n\E(BG_n)\leq4r\).
Letting \(r\downarrow0\) yields \(\E(BG_n)\to0\).
By \eqref{eq:split},
\(\E(G_n-G_n(0))=\E(\zeta BG_n)\leq2\E(BG_n)\), and the mean-value
property gives \(\norm{G_n(0)}_Y\leq1\). Hence
\[
 L_n\le\norm{G_n(0)}_Y+C\,\E(G_n-G_n(0))^{1/4}\leq1+o(1).
\]
This proves \(C=1\).
\end{proof}

\subsection{Induction on the number of variables}\label{sec:induction}

\begin{proof}[Proof of Theorem~\ref{thm:helson}\,\eqref{thm:helson:1}]
We prove \eqref{eq:finite} by induction.
The case \(d=1\) follows from Nehari's theorem. Suppose the
estimate holds in \(d-1\) variables and write
\[
 b(\zeta,w)=\sum_{j=0}^n \zeta^j b_j(w),\qquad
 V=\operatorname{span}\{b_0,\ldots,b_n\},\qquad w\in\T^{d-1}.
\]
We may suppose \(V\ne\{0\}\). Map \(V\) linearly into
\(L^4(\N_0^{d-1}\times\T^{d-1})\), with counting measure on the first
factor, by
\[
                 (Iv)(\gamma,w)=B^\gamma v(w).
\]
This map is injective since the term for \(\gamma=0\) is \(v\).
Set \(Y=I(V)\) and take \(X\) to be its conjugate dual. Lemma~\ref{lem:trace}
gives \(\norm{Iv}_Y=\norm{\B_v}_{\mathcal S_4}\). For the given test polynomial
\(h\), define
\[
 G(\zeta)=I(b(\zeta,\cdot)),\qquad
 \ip{f(\zeta)}{Iv}=\int_{\T^{d-1}}h(\zeta,w)\overline{v(w)}\dm(w).
\]
The second expression is conjugate-linear in \(Iv\) and analytic in
\(\zeta\). Thus \(f\) and \(G\) are analytic polynomials with values
in \(X\) and \(Y\). For any \(v\in V\), the induction hypothesis gives
\[
 |\ip{f(\zeta)}{Iv}|\le\norm{Iv}_Y
                    \int_{\T^{d-1}}|h(\zeta,w)|\dm(w).
\]
Taking the supremum over the unit sphere of \(Y\) and integrating
in \(\zeta\), we find \(\norm f_1\le\norm h_{L^1(\T^d)}\).
Let \(B_1\) act on \(\zeta\), and let \(B_w^\gamma\) act on the
remaining variables. Since \(B^kG(\zeta)=I((B_1^kb)(\zeta,\cdot))\),
a second application of Lemma~\ref{lem:trace} yields
\[
 \E(G)=\sum_{k,\gamma}\int_{\T^d}
   |B_1^k B_w^\gamma b(\zeta,w)|^4\dm(\zeta,w)=\norm{\B_b}_{\mathcal S_4}^4.
\]
Since \([f,G]=(h,b)\), Theorem~\ref{th:vector} gives
\[
 |(h,b)|\leq\|f\|_1\E(G)^{1/4}
 \leq\|h\|_1\|\B_b\|_{\mathcal S_4}.
\]
This proves \eqref{eq:finite}. The approximation argument in
Subsection~\ref{sec:finite} now gives both assertions in
\eqref{thm:helson:1}. Equality holds for \(b=1\).
\end{proof}

\subsection{Determinants of independent linear forms}\label{sec:det}

To construct the counterexample in Theorem~\ref{thm:helson}\,\eqref{thm:helson:2},
we use disjoint sets of primes. On each set we need a polynomial
of unit \(L^2\) norm and small
\(L^1\) norm whose Hankel matrix has controlled \(\Sp\) norm
for every fixed \(p>4\). The determinant gives these three
properties simultaneously.

Let \(m,D\) be positive integers and denote the coordinate
functions on \(\T^{m^2D}\) by
\[
 z_{ijr},\qquad 1\leq i,j\leq m,\quad 1\leq r\leq D.
\]
With respect to normalized Haar measure, these functions are
independent and uniformly distributed on \(\T\).
Define
\[
 L_{ij}=\frac{1}{\sqrt D}\sum_{r=1}^D z_{ijr},
 \qquad
 f_{m,D}=\frac{1}{\sqrt{m!}}\det(L_{ij})_{i,j=1}^m.
\]
Let \(I_m=\{1,\ldots,m\}\) and let \(S_m\) denote its permutation group.
For \(\pi\in S_m\) and \(r\in I_D^m\), write
\(z^{\alpha(\pi,r)}=\prod_{i=1}^m z_{i,\pi(i),r_i}\). Then
\[
 f_{m,D}=\frac1{\sqrt{m!D^m}}\sum_{\pi\in S_m}
             \sum_{r\in I_D^m}\operatorname{sgn}(\pi)z^{\alpha(\pi,r)}.
\]
The \(m!D^m\) monomials of \(f_{m,D}\) are distinct and have
coefficients of modulus \((m!D^m)^{-1/2}\). In particular
\(\|f_{m,D}\|_2=1\).

\begin{proposition}\label{prop:det}
Let \(m,D\) be positive integers.
\begin{partslist}
\item\label{prop:det:1}
The nonzero singular values of \(\B_{f_{m,D}}\), counted with
multiplicity, consist of \(\binom{m}{k}^{2}\) copies of
\[
 \binom{m}{k}^{-1/2},\qquad k=0,\ldots,m.
\]
\item\label{prop:det:2} The symbol norm is \(N(f_{m,D})=1/\|f_{m,D}\|_1\).
\item\label{prop:det:3} The first absolute moment satisfies
\[
 \inf_{D\geq1}\|f_{m,D}\|_1=\lim_{D\to\infty}\|f_{m,D}\|_1
 =a_m:=\prod_{j=1}^m\frac{\Gamma(j+1/2)}{\sqrt j\,\Gamma(j)} .
\]
As \(m\to\infty\), \(a_m\asymp m^{-1/8}\).
\end{partslist}
\end{proposition}

\begin{proof}
\eqref{prop:det:1}
For \(\kappa,\lambda\in\N_0^{m^2D}\), we have
\[
 H(f_{m,D})_{\kappa,\lambda}
 =\B_{f_{m,D}}(z^\kappa,z^\lambda)
 =\overline{\widehat f_{m,D}(\kappa+\lambda)}.
\]
It follows from the expansion of \(f_{m,D}\) that
\[
 H(f_{m,D})_{\kappa,\lambda}\ne0
 \quad\Longleftrightarrow\quad
 \kappa+\lambda=\alpha(\pi,r)
\]
for some \(\pi\in S_m\) and \(r\in I_D^m\).

For \(S,T\subseteq I_m\) with \(|S|=|T|=k\), let
\(\mathcal R_{S,T}\) consist of all multi-indices \(\kappa\)
for which there exist a bijection \(\sigma_\kappa:S\to T\)
and integers \(r_i\in I_D\), \(i\in S\), such that
\[
 z^\kappa=\prod_{i\in S}z_{i,\sigma_\kappa(i),r_i}.
\]
The bijection \(\sigma_\kappa\) and the indices \(r_i\) are
uniquely determined by \(\kappa\). Hence
\[
 |\mathcal R_{S,T}|=k!D^k,
 \qquad \mathcal R_{\varnothing,\varnothing}=\{0\}.
\]

Suppose that \(H(f_{m,D})_{\kappa,\lambda}\ne0\). Then
\[
 z^\kappa z^\lambda
 =\prod_{i=1}^m z_{i,\pi(i),r_i}
\]
for some \(\pi\in S_m\) and \(r\in I_D^m\).
Since the factors on the right are distinct, there is a unique
subset \(S\subseteq I_m\) such that
\[
 z^\kappa=\prod_{i\in S}z_{i,\pi(i),r_i},
 \qquad
 z^\lambda=\prod_{i\in S^c}z_{i,\pi(i),r_i}.
\]
Setting \(T=\pi(S)\), we obtain
\[
 \kappa\in\mathcal R_{S,T},
 \qquad
 \lambda\in\mathcal R_{S^c,T^c}.
\]

Conversely, let \(\kappa\in\mathcal R_{S,T}\) and
\(\lambda\in\mathcal R_{S^c,T^c}\). Define \(\pi\in S_m\) by
\[
 \pi(i)=
 \begin{cases}
 \sigma_\kappa(i),&i\in S,\\
 \sigma_\lambda(i),&i\in S^c.
 \end{cases}
\]
Then, for some \(r\in I_D^m\),
\[
 z^\kappa z^\lambda=z^{\alpha(\pi,r)},
 \qquad
 H(f_{m,D})_{\kappa,\lambda}
 =\frac{\operatorname{sgn}(\pi)}{\sqrt{m!D^m}}\ne0.
\]
Since the sets \(\mathcal R_{S,T}\) are pairwise disjoint,
deleting the zero rows and columns and reordering the remaining
rows and columns yields the block diagonal matrix
\[
 \bigoplus_{\substack{S,T\subseteq I_m\\|S|=|T|}}A_{S,T},
 \qquad
 A_{S,T}
 =\bigl(H(f_{m,D})_{\kappa,\lambda}\bigr)_{
 \kappa\in\mathcal R_{S,T},\,
 \lambda\in\mathcal R_{S^c,T^c}}.
\]

For \(k\geq1\), write
\(S=\{s_1<\cdots<s_k\}\) and \(T=\{t_1<\cdots<t_k\}\).
For each \(\kappa\in\mathcal R_{S,T}\), define
\(\tau_\kappa\in S_k\) by
\[
 \sigma_\kappa(s_i)=t_{\tau_\kappa(i)},
 \qquad 1\leq i\leq k.
\]
Let \(u_{S,T}\) be the column vector with entries
\[
 u_{S,T}(\kappa)=\operatorname{sgn}(\tau_\kappa),
 \qquad \kappa\in\mathcal R_{S,T},
\]
and set \(u_{\varnothing,\varnothing}(0)=1\).
By the Laplace expansion along the rows in \(S\),
\[
 \operatorname{sgn}(\pi)
 =(-1)^{\sum_{i\in S}i+\sum_{j\in T}j}
 u_{S,T}(\kappa)u_{S^c,T^c}(\lambda).
\]
Consequently,
\[
 A_{S,T}
 =\frac{(-1)^{\sum_{i\in S}i+\sum_{j\in T}j}}
        {\sqrt{m!D^m}}\,
 u_{S,T}u_{S^c,T^c}^*.
\]
Thus \(A_{S,T}\) has rank one, and its only nonzero singular
value is
\[
 \frac{\|u_{S,T}\|_2\|u_{S^c,T^c}\|_2}{\sqrt{m!D^m}}
 =\left(\frac{k!D^k(m-k)!D^{m-k}}{m!D^m}\right)^{1/2}
 =\binom{m}{k}^{-1/2}.
\]
For each \(0\leq k\leq m\), there are \(\binom{m}{k}^2\)
choices of the pair \((S,T)\).

\eqref{prop:det:2}
Since \(\|f_{m,D}\|_2=1\), taking \(f_{m,D}/\|f_{m,D}\|_1\)
in \eqref{eq:pre-N-duality} gives
\(N(f_{m,D})\geq1/\|f_{m,D}\|_1\).
For the reverse inequality, set
\[
 \Phi=\frac{f_{m,D}}{\|f_{m,D}\|_1\,|f_{m,D}|}
 \quad\text{on } \{f_{m,D}\ne0\},
 \qquad \Phi=0\quad\text{on } \{f_{m,D}=0\}.
\]
By the multilinearity of the determinant,
\[
 \Phi\bigl((\rho_i\eta_jz_{ijr})_{i,j,r}\bigr)
 =\prod_{i=1}^m(\rho_i\eta_i)\Phi(z),
 \qquad \rho,\eta\in\T^m.
\]
Comparing Fourier coefficients, we obtain
\[
 \sum_{j=1}^m\sum_{r=1}^D\kappa_{ijr}=1
 \quad(i\in I_m),\qquad
 \sum_{i=1}^m\sum_{r=1}^D\kappa_{ijr}=1
 \quad(j\in I_m)
\]
whenever \(\widehat\Phi(\kappa)\ne0\).
For \(\kappa\in\N_0^{m^2D}\), these identities imply that
\(\kappa=\alpha(\pi,r)\) for some \(\pi\in S_m\) and
\(r\in I_D^m\).

For each \(i,j\), permuting \(z_{ij1},\ldots,z_{ijD}\) leaves
\(\Phi\) unchanged. Thus \(\widehat\Phi(\alpha(\pi,r))\) is
independent of \(r\). The substitution
\(z_{ijr}\mapsto z_{i,\pi(j),r}\) multiplies \(\Phi\) by
\(\operatorname{sgn}(\pi)\), so
\[
 \widehat\Phi(\alpha(\pi,r))
 =\operatorname{sgn}(\pi)\,
   \widehat\Phi(\alpha(\mathrm{id},r)).
\]
Comparison with the expansion of \(f_{m,D}\) gives
\(P_+\Phi=c f_{m,D}\) for some \(c\in\C\). Since
\(\|f_{m,D}\|_2=1\),
\[
 c=(P_+\Phi,f_{m,D})=(\Phi,f_{m,D})
 =\frac1{\|f_{m,D}\|_1}\int_{\T^{m^2D}}|f_{m,D}|\dm=1.
\]
Consequently,
\[
 N(f_{m,D})\leq\|\Phi\|_\infty
 =\frac1{\|f_{m,D}\|_1}.
\]

\eqref{prop:det:3}
Fix \(m\). Let \(Z=(Z_{ij})_{i,j=1}^m\), where the \(Z_{ij}\)
are independent standard complex Gaussian random variables with
density \(\pi^{-1}e^{-|z|^2}\) on \(\C\), independent of the
family \((z_{ijr})_{i,j,r}\).

By the multivariate central limit theorem and continuity of the
determinant,
\[
 (L_{ij})_{i,j=1}^m\xrightarrow[D\to\infty]{\mathrm d}Z,
 \qquad
 f_{m,D}\xrightarrow[D\to\infty]{\mathrm d}
 \frac{\det Z}{\sqrt{m!}}.
\]
Since \(\sup_{D\geq1}\|f_{m,D}\|_2=1\), uniform integrability gives
\[
 \lim_{D\to\infty}\|f_{m,D}\|_1
 =\frac{\mathbb E|\det Z|}{\sqrt{m!}}.
\]

For \(0\leq k\leq m\), define \(A_k\) by
\[
 (A_k)_{ij}=
 \begin{cases}
 Z_{ij},&1\leq i\leq k,\\
 L_{ij},&k<i\leq m.
 \end{cases}
\]
For \(1\leq k\leq m\), let \(\mathbb E_k\) denote conditional
expectation given all rows except the \(k\)-th, and let \(c_j\)
be the common cofactor of the \((k,j)\) entry of \(A_{k-1}\)
and \(A_k\). Expanding along the \(k\)-th row gives
\[
 \det A_{k-1}
 =\frac1{\sqrt D}\sum_{j=1}^m\sum_{r=1}^D c_jz_{kjr},
 \qquad
 \det A_k=\sum_{j=1}^m c_jZ_{kj}.
\]
By Sawa's sharp Khintchine inequality~\cite{Sawa} and the
unitary invariance of the complex Gaussian distribution,
\[
 \begin{aligned}
 \mathbb E_k|\det A_{k-1}|
 &\geq\frac{\sqrt\pi}{2}
 \left(\sum_{j=1}^m\sum_{r=1}^D
 \frac{|c_j|^2}{D}\right)^{1/2}\\
 &=\frac{\sqrt\pi}{2}
 \left(\sum_{j=1}^m|c_j|^2\right)^{1/2}\\
 &=\mathbb E_k\left|\sum_{j=1}^m c_jZ_{kj}\right|
 =\mathbb E_k|\det A_k|,
 \end{aligned}
\]
where \(\mathbb E|Z_{k1}|=\sqrt\pi/2\). Consequently,
\[
 \mathbb E|\det A_0|
 \geq\mathbb E|\det A_1|
 \geq\cdots\geq\mathbb E|\det A_m|,
\]
and hence
\[
 \inf_{D\geq1}\|f_{m,D}\|_1
 =\lim_{D\to\infty}\|f_{m,D}\|_1
 =\frac{\mathbb E|\det Z|}{\sqrt{m!}}.
\]

Let \(Z_{\cdot j}\) denote the \(j\)-th column of \(Z\), and set
\[
 X_j=\dist\bigl(
 Z_{\cdot j},
 \operatorname{span}\{Z_{\cdot1},\ldots,Z_{\cdot,j-1}\}
 \bigr)^2,\qquad 1\leq j\leq m.
\]
By the Gram--Schmidt process,
\[
 |\det Z|^2=\prod_{j=1}^m X_j.
\]
Since the first \(j-1\) columns are almost surely linearly
independent, unitary invariance gives
\[
 \bigl(X_j\mid Z_{\cdot1},\ldots,Z_{\cdot,j-1}\bigr)
 \overset{\mathrm d}{=}
 \sum_{i=1}^{m-j+1}|Z_{ij}|^2
 \sim\operatorname{Gamma}(m-j+1,1).
\]
Thus \(X_1,\ldots,X_m\) are independent, and
\[
 \begin{aligned}
 \frac{\mathbb E|\det Z|}{\sqrt{m!}}
 &=\frac1{\sqrt{m!}}\prod_{j=1}^m\mathbb E X_j^{1/2}\\
 &=\frac1{\sqrt{m!}}\prod_{j=1}^m
 \frac{\Gamma(m-j+3/2)}{\Gamma(m-j+1)}\\
 &=\prod_{j=1}^m\frac{\Gamma(j+1/2)}
 {\sqrt j\,\Gamma(j)}
 =a_m.
 \end{aligned}
\]
Finally, Stirling's formula gives
\[
 \log a_m
 =\sum_{j=1}^m
 \left(-\frac1{8j}+O(j^{-2})\right)
 =-\frac18\log m+O(1),
\]
so \(a_m\asymp m^{-1/8}\).
\end{proof}

It follows in particular that
\[
 \|\B_{f_{m,D}}\|_{\mathcal S_4}^4=m+1,\qquad
 \sup_{D\geq1}\frac{N(f_{m,D})}
  {\|\B_{f_{m,D}}\|_{\mathcal S_4}}
 =\frac1{(m+1)^{1/4}a_m}\asymp m^{-1/8}.
\]
The endpoint ratio tends to zero. For \(p>4\), the
\(\Sp\) norm stays bounded as \(m\) increases.

\subsection{A Helson form with no \texorpdfstring{\(L^r\)}{L\string^r}
symbol for any \texorpdfstring{\(r>2\)}{r greater than two}}
\label{sec:helson-example}

\begin{proof}[Proof of Theorem~\ref{thm:helson}\,\eqref{thm:helson:2}]
For \(p>4\) set \(\delta=p/2-2\). Proposition~\ref{prop:det}\,\eqref{prop:det:1}
and \(\binom{m}{k}\geq\binom{2k}{k}\geq2^k\) for \(k\leq m/2\) give
\[
 \|\B_{f_{m,D}}\|_{\Sp}^p
   =\sum_{k=0}^m\binom{m}{k}^{-\delta}
   \leq 2\sum_{k\geq0}2^{-k\delta}.
\]
By Proposition~\ref{prop:det}\,\eqref{prop:det:3}, for each \(j\geq1\) choose \(m_j\) large and then \(D_j\) large
enough that \(f_j=f_{m_j,D_j}\) satisfies
\(\|f_j\|_1\leq2^{-j^2}\). Use disjoint sets of primes for
different \(j\) and set
\[
 b=\sum_{j\geq1}2^{-j}f_j,\qquad
 a_n=\overline{\widehat b(\alpha(n))}.
\]
Every monomial is squarefree. Since the \(f_j\) have zero mean
and depend on disjoint sets of variables, they are orthonormal
and the series converges in \(H^2\). Denote the sequence associated
with \(f_j\) by \(a^{(j)}\). As in Subsection~\ref{sec:adjoin},
splitting off the unused variables identifies \(M_{a^{(j)}}\)
with \(H(f_j)\otimes P_0\). Thus, for every fixed \(p>4\),
\[
 \sum_{j\geq1}2^{-j}\|M_{a^{(j)}}\|_{\Sp}
 \leq\left(\frac{2}{1-2^{-\delta}}\right)^{1/p}.
\]
The matrix series converges absolutely in \(\Sp\) and entrywise to
\(M_a\). This argument accounts for the row and column indexed by \(1\),
which the summands share.

Suppose \(P_+\Phi=b\) with
\(\Phi\in L^r\), where \(2<r\leq\infty\), and let \(1/s+1/r=1\).
Interpolation between \(L^1\) and \(L^2\) yields
\[
 2^{-j}=|(f_j,\Phi)|
   \leq \|\Phi\|_r\|f_j\|_s
   \leq \|\Phi\|_r\,2^{-j^2(2/s-1)} .
\]
This is impossible since \(2/s-1>0\).
\end{proof}

\begin{remark}
The squarefree series \(F=\sum_j2^jf_j\) belongs to every
\(H^s(\T^\infty)\), \(1\leq s<2\), by the same interpolation estimate.
It admits no weak factorization, since \( |(F,f_j)|=2^j\) whereas
\(\|\B_{f_j}\|=1\) by Proposition~\ref{prop:det}\,\eqref{prop:det:1}.
\end{remark}

\subsection{Exponential growth of the optimal constant}

For \(0<p<\infty\) and \(d\geq1\), set
\[
 C_{p,d}=\sup_{0\ne b\in\mathcal P_d}
 \frac{N(b)}{\|\B_b\|_{\Sp}}.
\]
By Theorems~\ref{thm:schatten}\,\eqref{thm:schatten:1}
and~\ref{thm:helson}\,\eqref{thm:helson:1},
\[
 C_{p,d}=1\quad(0<p\leq4),\qquad
 C_{p,d}\leq(6p)^{d-1}\quad(p>4).
\]

Fix \(p>4\). By Proposition~\ref{prop:det}\,\eqref{prop:det:2}
and the construction in Subsection~\ref{sec:helson-example},
the polynomials \(f_j\) satisfy
\[
 \sup_{j\geq1}\|\B_{f_j}\|_{\Sp}<\infty,
 \qquad
 N(f_j)=\frac1{\|f_j\|_1}\geq2^{j^2}.
\]
Hence \(\sup_{d\geq1}C_{p,d}=\infty\).

For \(b\in\mathcal P_d\) and \(c\in\mathcal P_e\) in disjoint
sets of variables, we have
\[
 H(bc)=H(b)\otimes H(c),
 \qquad
 \|\B_{bc}\|_{\Sp}
 =\|\B_b\|_{\Sp}\|\B_c\|_{\Sp}.
\]
Taking products of bounded symbols gives
\(N(bc)\leq N(b)N(c)\), while taking products of test
polynomials in \eqref{eq:pre-N-duality} gives the reverse
inequality. Thus
\[
 N(bc)=N(b)N(c),
 \qquad
 C_{p,d+e}\geq C_{p,d}C_{p,e}.
\]
Applying Fekete's lemma to the superadditive sequence
\((\log C_{p,d})_{d\geq1}\), we obtain
\[
 1<\lim_{d\to\infty}C_{p,d}^{1/d}
 =\sup_{d\geq1}C_{p,d}^{1/d}
 \leq6p.
\]

\subsection{A refinement of Helson's inequality}\label{sec:helson-inequality}

Let \(h(z)=\sum_{n\geq1}c_n z^{\alpha(n)}\) be the Bohr transform of a
Dirichlet polynomial \(\sum_{n\geq1}c_n n^{-s}\), and let \(d(n)\) denote
the number of positive divisors of \(n\). Helson's inequality
\cite[(2.10)]{Helson06} states that
\[
 \left(\sum_{n\geq1}\frac{|c_n|^2}{d(n)}\right)^{1/2}
 \leq \|h\|_{L^1(\T^\infty)}.
\]
For \(1\leq q<\infty\), set
\[
 Q_q(h)=\inf\left\{\|A\|_{\mathcal S_q}\ \middle|\
 A=(A_{jk})_{j,k\geq1}\in\mathcal S_q,\quad
 \sum_{jk=n}A_{jk}=c_n\quad(n\geq1)\right\}.
\]
For \(A\in\mathcal S_2\) satisfying the coefficient constraints,
the Cauchy--Schwarz inequality gives
\[
 \|A\|_{\mathcal S_2}^2
 =\sum_{n\geq1}\sum_{jk=n}|A_{jk}|^2
 \geq\sum_{n\geq1}\frac1{d(n)}
 \left|\sum_{jk=n}A_{jk}\right|^2
 =\sum_{n\geq1}\frac{|c_n|^2}{d(n)}.
\]
Equality holds when \(A_{jk}=c_n/d(n)\) for \(jk=n\).

\begin{corollary}\label{cor:helson-inequality}
For every analytic polynomial \(h(z)=\sum_{n\geq1}c_n z^{\alpha(n)}\) on
\(\T^\infty\),
\[
 \left(\sum_{n\geq1}\frac{|c_n|^2}{d(n)}\right)^{1/2}
 =Q_2(h)\leq Q_{4/3}(h)\leq\|h\|_1.
\]
The constant \(1\) is optimal. For every \(1\leq q<4/3\),
\(\sup_{h\ne0}Q_q(h)/\|h\|_1=\infty\).
\end{corollary}
\begin{proof}
The first inequality follows from \(\|A\|_{\mathcal S_2}
\leq\|A\|_{\mathcal S_{4/3}}\).
For finitely supported \(a=(a_n)_{n\geq1}\), put
\(b(z)=\sum_{n\geq1}\overline{a_n}z^{\alpha(n)}\).
By Theorem~\ref{thm:helson}\,\eqref{thm:helson:1}, the linear functional
\(\Lambda_h(M_a)=\sum_n c_na_n\) satisfies
\[
 |\Lambda_h(M_a)|=|(h,b)|
 \leq\|h\|_1 N(b)\leq\|h\|_1\|M_a\|_{\mathcal S_4}.
\]
By the Hahn--Banach theorem and \((\mathcal S_4)^*=\mathcal S_{4/3}\),
there exists
\(A\in\mathcal S_{4/3}\) with \(\|A\|_{\mathcal S_{4/3}}\leq\|h\|_1\)
such that, for every finitely supported \(a\),
\[
 \sum_n c_na_n=\Tr(AM_a)
 =\sum_{j,k\geq1}A_{jk}a_{jk}
 =\sum_n a_n\sum_{jk=n}A_{jk}.
\]
Taking \(a=e_n\) gives \(\sum_{jk=n}A_{jk}=c_n\), so
\(Q_{4/3}(h)\leq\|h\|_1\). Equality holds for \(h=1\).

Fix \(1\leq q<4/3\) and choose \(p>4\) with \(p'=p/(p-1)\geq q\).
For every \(A\) in the definition of \(Q_q(h)\), H\"older's inequality gives
\[
 |(h,b)|=|\Tr(AM_a)|
 \leq\|A\|_{\mathcal S_{p'}}\|M_a\|_{\Sp}
 \leq\|A\|_{\mathcal S_q}\|\B_b\|_{\Sp}.
\]
Taking the infimum over \(A\) and setting \(h=b=f_j\) from
Subsection~\ref{sec:helson-example}, we obtain
\[
 \frac{Q_q(f_j)}{\|f_j\|_1}
 \geq\frac{\|f_j\|_2^2}{\|f_j\|_1\|\B_{f_j}\|_{\Sp}}
 \geq\frac{2^{j^2}}{\sup_{k\geq1}\|\B_{f_k}\|_{\Sp}}
 \longrightarrow\infty. \qedhere
\]
\end{proof}

\phantomsection

\bigskip
\noindent\begin{minipage}{\linewidth}
\small
\textsc{School of Mathematical Sciences, Dalian University of Technology,
Dalian, Liaoning 116024, P.~R. China}\par
\smallskip
\begin{tabular}{@{}ll@{}}
Tengfei Ma & \href{mailto:503304283@qq.com}{\texttt{503304283@qq.com}}\\
Yufeng Lu  & \href{mailto:lyfdlut@dlut.edu.cn}{\texttt{lyfdlut@dlut.edu.cn}}\\
Chao Zu    & \href{mailto:zuchao@dlut.edu.cn}{\texttt{zuchao@dlut.edu.cn}}
\end{tabular}
\end{minipage}

\end{document}